\documentclass[a4paper,13pt,oneside,onecolumn,preprint,sort&compress]{elsarticle}
\usepackage{amscd}
\usepackage{bm}				
\usepackage{mathtools}		
\usepackage{booktabs}		
\usepackage{float}			
\usepackage{amssymb}
\usepackage{mathrsfs}
\usepackage{dsfont}
\usepackage{mathrsfs}
\usepackage{graphicx}
\usepackage{epstopdf}
\usepackage{subfigure}
\usepackage{color}
\usepackage{latexsym}
\usepackage{amsmath}
\usepackage{amsfonts}
\usepackage{amssymb}
\usepackage{epsf}
\usepackage{graphicx}
\usepackage{epsf}
\usepackage{stmaryrd}
\usepackage{multicol}
\usepackage{subfigure}
\usepackage{ifpdf}
\usepackage{amsmath}
\usepackage{bm}				
\usepackage{mathtools}		
\usepackage{booktabs}		
\usepackage{float}			
\usepackage{amsfonts}
\usepackage{amsthm}
\usepackage{mathrsfs}
\usepackage{color}
\usepackage{graphicx}
\usepackage{CJK}
\usepackage{multirow}
\usepackage{graphicx,natbib,amssymb,lineno}
\usepackage[justification=centering]{caption}
\usepackage{bm}
\usepackage{diagbox}
\usepackage{makecell}
\usepackage{algorithmicx}
\usepackage[ruled]{algorithm}
\usepackage{algcompatible}
\usepackage{algpseudocode}
\graphicspath{{figure/}}
\ifpdf
\usepackage[%
  pdftitle={Instructions for use of the document class
    elsart},%
  pdfauthor={},%
  pdfsubject={The preprint document class elsart},%
  pdfkeywords={instructions for use, elsart, document class},%
  pdfstartview=FitH,%
  bookmarks=true,%
  bookmarksopen=true,%
  breaklinks=true,%
  colorlinks=true,%
  linkcolor=blue,anchorcolor=blue,%
  citecolor=blue,filecolor=blue,%
  menucolor=blue,pagecolor=blue,%
  urlcolor=blue]{hyperref}
\else
\usepackage[%
  breaklinks=true,%
  colorlinks=true,%
  linkcolor=blue,anchorcolor=blue,%
  citecolor=blue,filecolor=blue,%
  menucolor=blue,pagecolor=blue,%
  urlcolor=blue]{hyperref}
\fi
\makeatletter
\def\elsartstyle{%
    \def\normalsize{\@setfontsize\normalsize\@xiipt{14.5}}
    \def\small{\@setfontsize\small\@xipt{13.6}}
    \let\footnotesize=\small
    \def\large{\@setfontsize\large\@xivpt{18}}
    \def\Large{\@setfontsize\Large\@xviipt{22}}
    \skip\@mpfootins = 18\p@ \@plus 2\p@
    \normalsize
} \@ifundefined{square}{}{} \makeatother

\theoremstyle{definition}

\newcommand{\ba}{\begin{array} }
\newcommand{\ea}{\end{array} }
\newcommand{\bae}{\begin{eqnarray}}
\newcommand{\eae}{\end{eqnarray}}
\newcommand{\bea}{\begin{eqnarray*}}
\newcommand{\eea}{\end{eqnarray*}}
\newcommand{\be}{\begin{equation}}
\newcommand{\ee}{\end{equation}}

\usepackage[text={6.5in,10.45in},centering]{geometry}

\begin{document}
\begin{frontmatter}
\title{A fast hierarchical radial basis functions method to reconstruct surfaces\tnoteref{cor1}}
\author{Haowei Liu}
\author {Zhiyong Liu$^{*}$}
\ead{zhiyong@nxu.edu.cn} \cortext[cor1]{Corresponding author.}
\author{Qiuyan Xu}
\author{Jiye Yang}
\address{School of Mathematics and Statistics, \\Ningxia University,
Yinchuan, China, 750021 }
\tnotetext[t1]{The research of the authors was supported by the Natural Science Foundations of China
(No.12061057, 12202219).}
\begin{abstract}
  Implicit surface reconstruction has a wide range of applications in point cloud processing, geometric modeling and simulation, medical imaging, face recognition and others. In this paper, a fast hierarchical radial basis functions method for 3D implicit surface reconstruction based on compactly supported radial basis functions is studied. We first need to construct a hierarchy of nested point sets from coarse to fine. Meanwhile, the hierarchical radial basis functions trial space is obtained by using progressively refined decentralized data sets and scaling the compactly supported radial basis functions with variable support radii. Then, the implicit surface is approximated in the hierarchical radial basis functions trial space by means of a set of 3D scattered data. We have tested the classic Stanford model, human bones, body parts and oil pump by using truncated exponential radial basis functions with strict positive definite properties. The hierarchical radial basis functions method is fast, easy to implement and can get satisfactory reconstruction results in a relatively small number of point sets.
\end{abstract}
\end{frontmatter}
\thispagestyle{empty}
\section{Introduction}
\par Surface reconstruction is the process of generating a continuous, smooth surface model from discrete data in the form of a given data point cloud or voxel data. The reconstructed model can eventually be used for visualization, diagnostic purposes and industrial reverse engineering \cite{1,2,3}. It is important in many fields, including medical imaging, geographic information systems (GIS), computer graphics and computer-aided design (CAD). In recent years, laser scanning technology has developed rapidly, and the point cloud data of the large complex model can be accurately obtained. However, generating accurate surface models from given point cloud data requires a lot of time and skill. Therefore, novel surface reconstruction techniques have attracted extensive attention.
\par Since the pioneering work of Ricci \cite{4} and Blinn \cite{5} in computer graphics, more scholars have focused on implicit surface modeling. Mousseau et al. \cite{6} proposed a level set and fast advancement method in image processing and computer vision. A new technique for modeling interpolated implicit surfaces was proposed in \cite{7}, which created an implicit function to describe the surface by utilizing variational scattering data interpolation. Meanwhile, combining the variational technique, Turk and O'brien proposed a novel shape transformation in \cite{8}. A method of integrating constraint estimation and surface reconstruction through a variational formula was presented in \cite{9}, which can be applied to any dimension and does not require discretization. Meanwhile, the moving least squares method has been widely used to reconstruct implicit surfaces \cite{10,11,12}. These works have effectively advanced the development of surface reconstruction techniques.
\par Recently, with the development of radial basis functions (RBFs), RBFs have been widely used in surface reconstruction because of their flexibility. A surface interpolation method with RBFs for medical imaging was proposed in \cite{13}. Meanwhile, Carr et al. \cite{14} proposed a fast reconstruction method for 3D objects based on RBFs, which combined with a greedy algorithm to effectively improve computational efficiency. By improving the FMM program for single-point evaluation, a new efficient implicit surface reconstruction method based on RBFs interpolation for surface following method was studied in \cite{15}. The 3D surface of human bone was reconstructed in \cite{16} by B-spline interpolation based on CT scan images. Liu et al. \cite{17} presented an idea of implicit surface reconstruction by utilizing global RBF to solve the Helmholtz equation, and good reconstruction results are obtained with fewer interior points. However, the global RBF method produces a dense interpolating matrix, and when the points become dense, the properties of the matrix are very poor, even ill. Meanwhile, with the encryption of the point set, the computational efficiency will be greatly reduced. Therefore, compactly supported RBFs (CSRBFs) have been extensively studied, such as the Wu function \cite{18}, the Wendland function \cite{19}, the truncated exponential radial basis function \cite{20}, and so on \cite{21}. Ohtake et al. \cite{22,23,24} proposed a multi-scale and adaptive algorithm with CSRBFs to reconstruct surfaces, which greatly improved efficiency and yielded satisfactory results. A quasi-interpolation method based on CSRBFs was studied to reconstruct implicit surfaces by Liu and Wang \cite{25}. Then, a new interpolation/approximation CSRBF was constructed in \cite{26} to reconstruct implicit surfaces based on the quasi-interpolation method. Alberto et al. \cite{27} proposed an efficient and robust method to reconstruct implicit surfaces by removing noise through least squares and combining it with a multi-level approach. A two-level method for implicit surface modeling with CSRBFs was proposed in \cite{28}. The use of CSRBFs effectively improves computational efficiency.
\par However, CSRBFs have narrowband support, so the choice of support set size is very important. Therefore, the use of CSRBFs is often accompanied by a trade-off principle \cite{21,29}, that is, when the points become denser, the reconstruction results with a larger support radius are better, but this may cause the discrete matrix to become dense, which increases the computational cost and even becomes unstable. Meanwhile, when using a CSRBF with a smaller support radius, the discrete matrix becomes sparse, but the results may be poor for recovering incomplete domains. Liu et al. \cite{30} first proposed the concept of hierarchical radial basis functions (H-RBFs). In this paper, a multilevel method based on H-RBFs to reconstruct implicit surfaces was studied. By constructing a set of nested point sets, we control the use of a larger support radius when the point set is sparse, but as the point set is encrypted, the support radius is reduced only on the newly added point sets. We have used the H-RBFs method to reconstruct classical models, skeletal models, human body parts, as well as mechanical models \cite{31,32,33}. The tests prove that the proposed method can obtain satisfactory results with fewer surface points.
\par The rest of this paper is organized as follows. An introduction to H-RBFs trial space and implicit surfaces is exhibited in Section 2. Section 3 describes the fitting of implicit surfaces via H-RBFs interpolation. The results and discussions of implicit surface reconstruction in different fields are exhibited in Section 4. Section 5 gives a brief summary of our research.
\section{Preliminaries}
\subsection{H-RBFs Trial Spaces}\par We first introduce the hierarchical radial basis functions (H-RBFs) trial space in $\mathbb{R}^{d}$. Let $\chi~=~\{\bm{\nu}_{1},\cdots,\bm{\nu}_{M}\}$ be a set of $M$ points in $\Omega\subseteq\mathbb{R}^{d}$, where $d$ is the dimension of the space. Next, we evaluate the sparsity of the point set by utilizing the following distance parameters:

\begin{equation*}
h_{\chi,\Omega}:=\mathop{\sup}_{\bm{\nu}\in\Omega}\mathop{\min}_{\bm{\nu}_{j}\in X}\|\bm{\nu}-\bm{\nu}_{j}\|_{2},
\end{equation*}
which is often referred to as the mesh norm or fill distance. It can be seen as the radius of the largest sphere that can be placed among the scattered points $\bm{\nu}_{j}$. By defining the fill distance, we can approximate the discrete distances of the scattered points similarly to uniform grid points. Then the H-RBFs trial space can be constructed by setting up a nested set of points

\begin{equation*}
\chi_{1} \subset \chi_{2} \subset \cdots \subset \chi_{j} \subset\cdots.
\end{equation*}
We describe the distance in the point set $\chi_{j}$ by $h_{j}$, where $h_{j}=h_{\chi_{j,\Omega}}$. In particular, we let $\chi_{j}^{*}=\{\bm{\nu}_{j}^{1},\bm{\nu}_{j}^{2},\cdots,\bm{\nu}_{j}^{M_{j}}\}$ represent the newly added points after encryption on the basis of the point set $\chi_{j-1}$, then we can obtain $\chi_{1}=\chi_{1}^{*},~\chi_{j}=\chi_{j}^{*}\cup \chi_{j-1},~j=2,3,\cdots.$
\par Let $\Psi: \mathbb{R}^{d}\rightarrow \mathbb{R}$ be one of the compactly supported radial basis functions~\cite{21}. We can rescale it (by a scaling parameter $\delta_{j} > 0$, and in the translation-invariant kernel-based case) as
\begin{equation}
\Psi_{j}(\cdot,\bm{\xi})=\delta_{j}^{-d}\Psi(\frac{(\cdot,\bm{\xi})}{\delta_{j}}),\quad \bm{\xi} \in \chi_{j}^{\ast},~j=1,2,\cdots.
\label{e1}
\end{equation}
\begin{figure}[H]
\centering
\includegraphics[width=4in]{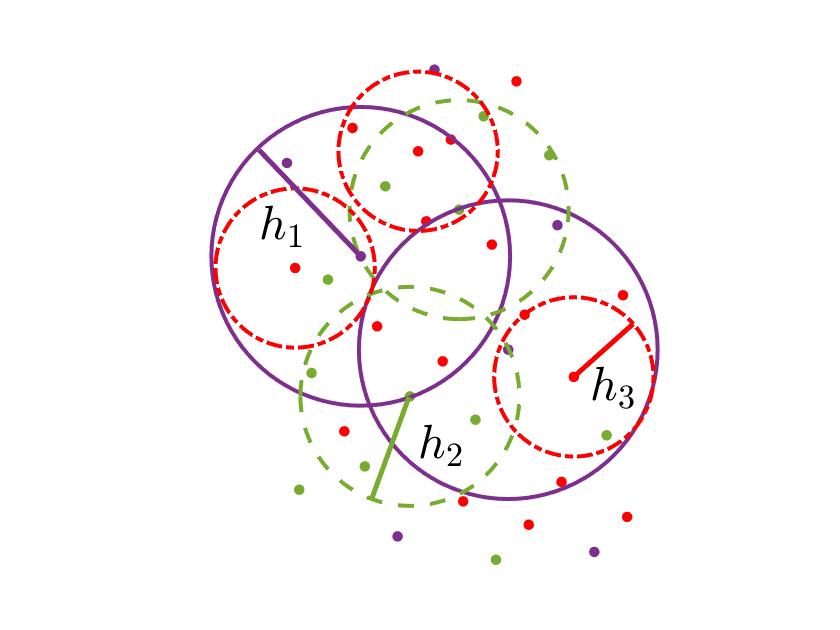}
\caption{Support plot of hierarchical radial basis functions (three-level schematic).} \label{t1}
\end{figure}
\par As shown in Fig.~\ref{t1}, to satisfy that the support radius of $\Psi_{j}$ becomes smaller as new points become dense, we will choose

$$\delta_{j}=\frac{h_{j}}{\gamma},~0<\gamma<1.$$
Then, we define $W_{j}=\mathrm{span} \{\Psi(\delta_{j}^{-1}(\cdot,\bm{\xi})):\bm{\xi}\in \chi_{j}^{\ast}\}$ for $j=1,2,\cdots$, and let $V_{1}=W_{1},~V_{j}=V_{j-1}\bigoplus W_{j},~(j=2,\cdots)$. We can obtain the H-RBFs trial spaces in the following form

$$ V_{j}=\mathrm{span}\{\underbrace{\Psi_{1}(\cdot,\bm{\xi}_{1}^{1}),\cdots,\Psi_{1}(\cdot,\bm{\xi}_{1}^{M_{1}})}    ,\cdots,\underbrace{\Psi_{j}(\cdot,\bm{\xi}_{j}^{1}),\cdots,\Psi_{j}(\cdot,\bm{\xi}_{j}^{M_{j}})}\}.
$$
For any $f\in V_{j}$, we can get
\begin{equation}
f(\bm{u})=\sum_{s=1}^{j}\sum_{k=1}^{M_{s}}b_{s}^{k}\Psi_{s}(\bm{u},\bm{\xi}_{s}^{k}).\label{e2}
\end{equation}
\subsection{Implicit surfaces}
\par Before describing the H-RBFs interpolation, we first briefly introduce the concepts of implicit function and implicit surfaces. An implicit function is a function that assigns a scalar value ($f(\bm{u})$) to a point ($\bm{u}$), which can indicate whether the point is in the position of the described shape (on, inside, or outside)~\cite{34}. Therefore, it provides a way to determine the location of a point relative to the shape without explicitly defining its boundaries or parameters. In this paper, we mainly consider the representation and reconstruction of 3D surfaces, but the shape function is not only limited to describing 3D shapes, it can be extended to any dimension.
\begin{figure}[H]
\centering
\includegraphics[width=2.5in]{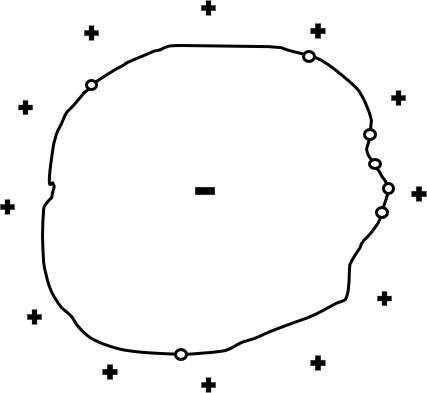}
\caption{The schematic diagram of internal and exterior constraints.} \label{t2}
\end{figure}
\par The implicit surfaces reconstruction problem can be simply described as given $m$ distinct points $\{\bm{u}_{i}\}_{i=1}^{m}$ on a surface $S \subset \mathbb{R}^{3}$, to find a surface $S'$ to reasonably approximate $S$. We call that an implicit function defines an implicit surface $S$ if $f(\bm{u})=0$ is satisfied for all $\bm{u}\in S$~\cite{14}. Our research is devoted to finding an implicit function to model implicit surfaces quickly and accurately. In our study below, we use $f(\bm{u})>0$ to indicate that the point $\bm{u}$ is located on the exterior of the surface, and similarly $f(\bm{u})<0$ to indicate that the point $\bm{u}$ is located on the interior of the surface (as shown in Fig.~\ref{t2}).
\section{Fitting implicit surfaces via H-RBFs interpolation}
\par This section describes the H-RBFs interpolation to fit implicit surfaces in detail. According to Section 2, we need to find an implicit function $f(\bm{u})$ such that $f(\bm{u}_{i})=0$ is satisfied for all surface points $\bm{u}_{i}$. Thus, we can transform the simulation of an implicit surface into an interpolation problem. However, it clearly leads to a trivial solution that $f(\bm{u})$ is zero everywhere, so we need to extend to produce non-surface points and non-zero values. Then we can get the following meaningful interpolation problem, namely
\begin{equation}
\begin{split}
\left\{
\begin{aligned}
&f(\bm{u}_{i})=0,\quad i=1,2,\cdots N \quad\quad\quad\quad\quad~~\text{(on-surface points)},\\
&f(\bm{u}_{i})=h_{i},\quad i=N+1,N+2,\cdots M \quad \text{(non-surface points)},
\end{aligned}
\right.
\end{split}\label{e3}
\end{equation}
where $h_{i}$ denotes the scalar value of the implicit function at the i-th non-surface point.
\begin{figure}[H]
\centering
\includegraphics[width=2.5in]{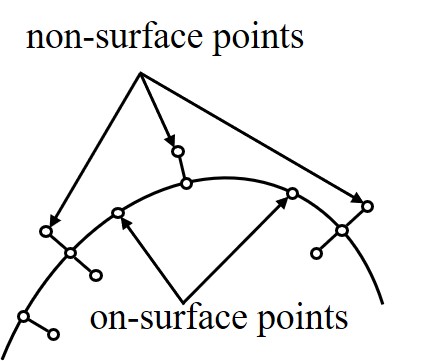}
\caption{The schematic diagram for generating off-surface points.} \label{t3}
\end{figure}
\par We need a given set of points $\bm{u}_{i}=(x_{i},y_{i},z_{i})$ on the implicit surface $S$, as well as to obtain the coordinates of the non-points in Eq.~(\ref{e3}). Similar to Turk and O'Brien~\cite{34}, we use the normal vector to generate these non-surface points by projecting them in the direction of the normals (as shown in Fig.~\ref{t3}), namely
\begin{equation}
\begin{split}
\left\{
\begin{aligned}
&\bm{u}_{i}^{\text{out}}=\bm{u}_{i}^{\text{on}}+d_{i}\mathbf{n}_{i};\\
&\bm{u}_{i}^{\text{in}}=\bm{u}_{i}^{\text{on}}-d_{i}\mathbf{n}_{i},
\end{aligned}
\right.
\end{split}\label{e4}
\end{equation}
where $\mathbf{n}_{i}$ denotes the unit outer normal vector at $\bm{u}_{i}^{\text{on}}$ which can be obtained during data acquisition or adjacent estimated from points, $d_{i}$ denotes the projected distance of the point $\bm{u}_{i}^{\text{on}}$ in the direction of the extended normal, and $\bm{u}_{i}^{\text{in}},~\bm{u}_{i}^{\text{on}},~\bm{u}_{i}^{\text{out}}$ denote points inside, on, and outside the surface, respectively. The non-surface points can be generated inwards or outwards by extending normals. carr et al.~\cite{14} showed that distributing the non-surface points on both sides of the surface would produce better results. Therefore, we take the extension of the normal direction to both sides as the collocation point and regard $|h_{i}|$ as $d_{i}$ in our study.
\par
\begin{figure}[H]
\begin{minipage}[t]{0.5\textwidth}
\centering
\includegraphics[width=3 in]{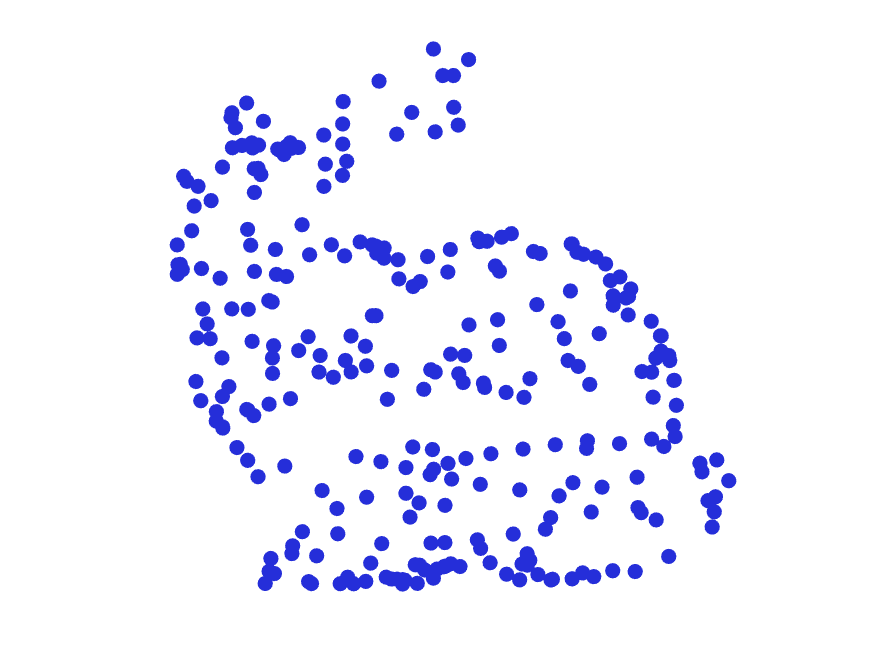}
\subfigure{(a) level 1}
\end{minipage}%
\begin{minipage}[t]{0.5\textwidth}
\centering
\includegraphics[width=3 in]{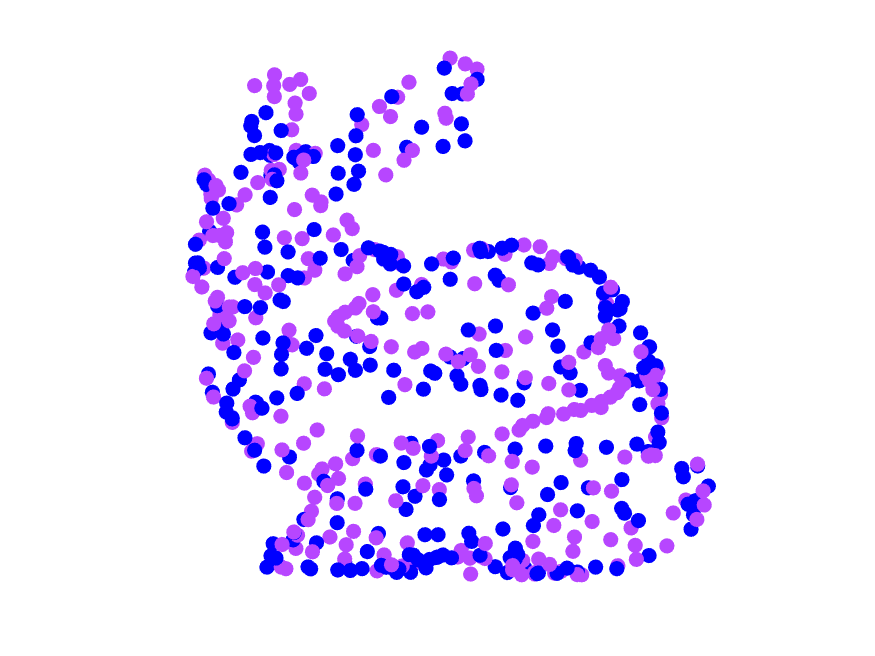}
\subfigure{(b) level 2}
\end{minipage}%
\\
\begin{minipage}[t]{0.5\textwidth}
\centering
\includegraphics[width=3 in]{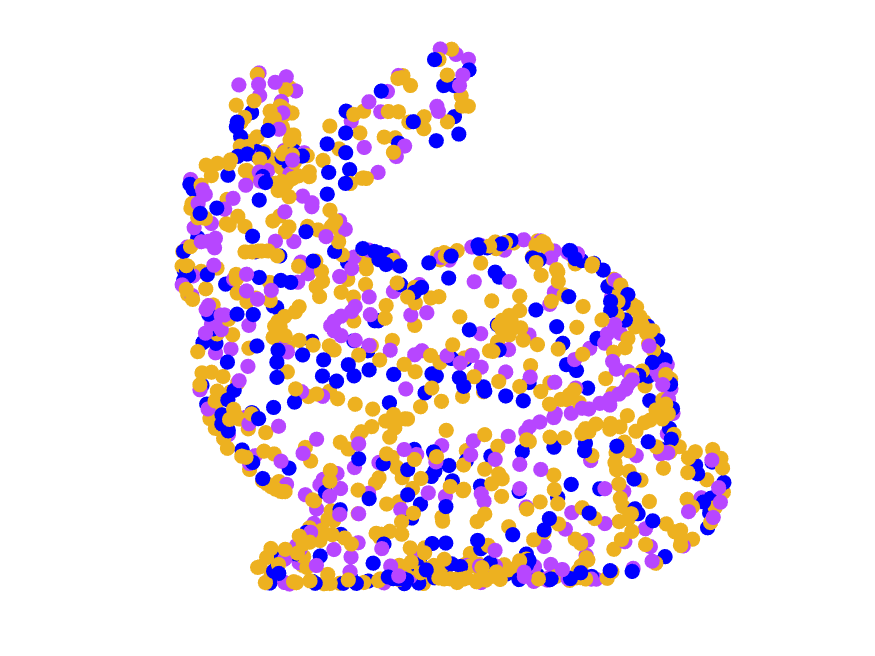}
\subfigure{(c) level 3}
\end{minipage}%
\begin{minipage}[t]{0.5\textwidth}
\centering
\includegraphics[width=3 in]{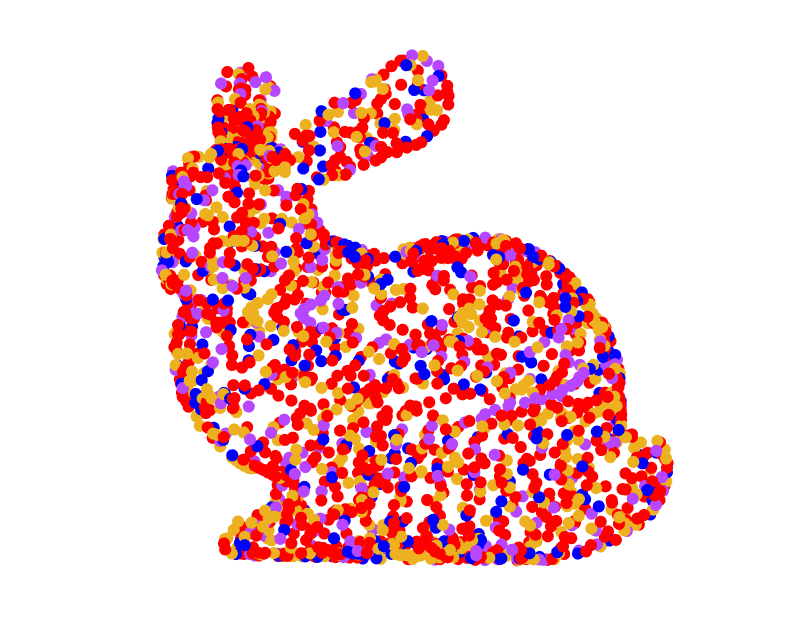}
\subfigure{(d) level 4}
\end{minipage}%
\caption{The schematic diagram of nested point sets (four level).} \label{t4}
\end{figure}

 Let's revisit the interpolation problem Eq.~(\ref{e3}), which can be uniformly written in the following form
\begin{equation}
f(\bm{u}_{i})=h_{i},\quad i=1,2,\cdots M,
\label{e5}
\end{equation}
where

\begin{equation*}
\begin{split}h_{i}=
\left\{
\begin{aligned}
&0,\quad\quad\quad\quad\text{$\bm{u}_{i}$ on the surface};\\
&d_{i},\quad\quad\quad~~\text{$\bm{u}_{i}$ outside the surface};\\
&-d_{i},~~~~~~~\hspace{0.12em}\text{$\bm{u}_{i}$ inside the surface}.
\end{aligned}
\right.
\end{split}
\end{equation*}
Then, we consider using H-RBFs interpolation to simulate implicit surfaces. According to Eq.~(\ref{e2}), we can obtain

$$f(\bm{u}_{i})=\sum_{s=1}^{j}\sum_{k=1}^{M_{s}}b_{s}^{k}\Psi_{s}(\bm{u}_{i},\bm{\xi}_{s}^{k})=h_{i},\quad\quad\bm{\xi}_{s}^{k}\in\chi_{s}^{*},~i=1,2\cdots j,$$
where $j$ denotes the number of levels, $\bm{\xi}_{s}^{k}~(k=1,2,\cdots,M_{s})$ denote the newly added points after encryption on the basis of last level. The schematic diagram of four-level point sets distribution on a surface is exhibited in Fig.~\ref{t4}. Here the points on level 1 are shown in blue, and new points on levels 2, 3, and 4 compared to the previous level are shown in purple, orange, and red, respectively. As the number of surface points $N$ increases, the size of the matrix becomes large, similar to the idea of reducing the center \cite{14}, we only take the surface points and the outward extension points as the center, which greatly reduces the computational cost and also effectively avoids the phenomenon that the point set is too concentrated.
\par The Eq.~(\ref{e5}) can be written in matrix form as follows
\begin{equation}
A\bm{b}=
\left[
A_{1}~A_{2}~\cdots~A_{j}
\right]
\bm{b}=\bm{h},
\label{e6}
\end{equation}
where

\begin{equation*}
A_{s}=
\left[
\begin{array}{cccc}
(\Psi_{s})(\bm{u}_{1},\bm{\xi}_{s}^{1})&(\Psi_{s})(\bm{u}_{1},\bm{\xi}_{s}^{2})&\cdots&(\Psi_{s})(\bm{u}_{1},\bm{\xi}_{s}^{M_{s}})\\
(\Psi_{s})(\bm{u}_{2},\bm{\xi}_{s}^{1})&(\Psi_{s})(\bm{u}_{2},\bm{\xi}_{s}^{2})&\cdots&(\Psi_{s})(\bm{u}_{2},\bm{\xi}_{s}^{M_{s}})\\
\vdots&\vdots&\ddots&\vdots\\
(\Psi_{s})(\bm{u}_{M},\bm{\xi}_{s}^{1})&(\Psi_{s})(\bm{u}_{M},\bm{\xi}_{s}^{2})&\cdots&(\Psi_{s})(\bm{u}_{M},\bm{\xi}_{s}^{M_{s}})\\
\end{array}
\right],~~s=1,2,\cdots,j,
\end{equation*}
and

\begin{equation*}
\bm{b}=[b_{1}^{1},b_{1}^{2},\cdot\cdot\cdot,b_{j}^{M_{j}}]^{\mathrm{T}},\\
\end{equation*}
\begin{equation*}
\bm{h}=[h_{1},h_{2},\cdot\cdot\cdot,h_{M}]^{\mathrm{T}}.\\
\end{equation*}
\par By solving Eq.~(\ref{e6}) using the least squares method, we can get the unknown coefficient $\bm{b}$, meanwhile by bringing the coefficient $\bm{b}$ into Eq.~(\ref{e2}), the implicit function $f(\bm{u})$ can be constructed. However, as the number of surface points $N$ increases, the coefficient matrix $A$ in Eq.~(\ref{e6}) usually has poor conditioning. In fact, it usually has a trade-off principle \cite{21} in the compactly supported radial basis functions (CSRBFs) interpolation. Utilizing CSRBFs with larger support radii tends to yield better simulation results as the collocation points become denser. However, this could lead to a denser discrete matrix and even ill-conditioning, thereby increasing computational costs. Conversely, when employing CSRBFs with smaller support radii, the discrete matrix becomes sparser, but the simulation results may be unsatisfactory. Different from the common CSRBFs or multi-level CSRBFs fitting implicit surfaces, we only scale the support set of newly added points after splitting encryption. Through a large number of interpolation experiments, we verify that the H-RBFs interpolation not only retains the numerical accuracy but also effectively reduces the CPU time.
\par Algorithm \ref{alg:1} gives the detailed steps of the surface reconstruction process by H-RBFs interpolation.
\begin{algorithm}[H]
\caption{ }
\label{alg:1}
\begin{algorithmic}[1]
\State{Given a set of point sets $\{\bm{u}_{1},\bm{u}_{2},\cdots,\bm{u}_{N}\}$ satisfying a nested relation and the corresponding unit outer normal vector $\{\bm{n}_{1},\bm{n}_{2},\cdots,\bm{n}_{N}\}$.}
\State{Construct non-surface points $\{\bm{u}_{N+1},\bm{u}_{N+2},\cdots,\bm{u}_{M}\}$ through Eq.~(\ref{e4}) and arrange them into a set of points that satisfy a nested relationship.}
\State {Obtain the unknown vector $\bm{b}$ by solving Eq.~(\ref{e6}).}
\State{Find the smallest box $\mathcal{B}$ that can contain all collocation points ($\bm{u}_{i}^{\text{in}},~\bm{u}_{i}^{\text{on}},~\bm{u}_{i}^{\text{out}}$).}
\State{Divide the box uniformly and utilize the grid points as evaluation points.}
\State{Calculate the numerical solution at the evaluation point by using Eq.~(\ref{e2}).}
\State{Obtain the implicit surface $S^{'}$ by generating zero level-set via the "isosurface" command in the MATLAB}
\end{algorithmic}
\end{algorithm}
\section{Reconstruction results and discussions}
\par In this section, we will utilize H-RBFs interpolate to reconstruct the implicit surface (classic Stanford model~\cite{31}, human bones and body parts and oil pump~\cite{32,33}) and the reconstruction results of different levels are exhibited. In all experiments, we use $M=3N$ collocation points and $2N$ central points, the number of points on each layer is encrypted in an approximate 2-fold relationship, and the radius of support satisfies $\delta_{k}=\sqrt[3]{2}\delta_{k-1}$. All simulations were conducted on a Laptop Intel Core I9 with 64 GB of RAM.
\par Liu and Xu construct a novel truncated exponential radial basis function (TERBF) and prove the strict positive definiteness of the TERBF. The TERBF can be represented as

$$\Psi_{j}(r)=(e^{(1-\varepsilon_{j}r)}-1)^{l}_{+},$$
where $r$ denotes Euclidean distance, $\varepsilon_{j}=\frac{1}{\delta_{j}}$ denotes shape parameter, and $l$ denotes a positive integer. $l=3$ is fixed in all experiments. In order to obtain high resolution reconstructed surfaces, we use $120^3=1728000$ evaluation points to calculate.
\subsection{Bunny}
\par The reconstruction of the classic Stanford bunny is first considered. We magnify the original scan point coordinates 7 times and the initial shape parameter is $\varepsilon_{0}=0.7$. Let $d_{min}$ represent the length of the longest side of $\mathcal{B}$ and $d=\frac{d_{min}}{400}$, where $\mathcal{B}$ denotes smallest box that can contain all collocation points and $d$ denotes the extended distance in Eq. (\ref{e4}).
\begin{figure}[H]
\centering
\subfigure{
\begin{minipage}[t]{0.25\linewidth}
\centering
\includegraphics[width=1.8in]{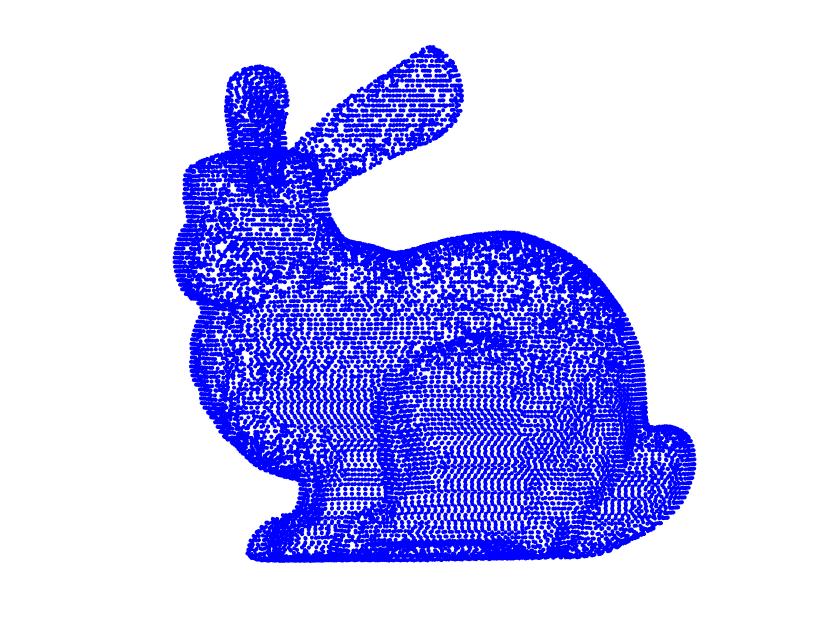}
\caption*{~~~~~~(a) scanning points}
\end{minipage}%
}%
\subfigure{
\begin{minipage}[t]{0.25\linewidth}
\centering
\includegraphics[width=1.8in]{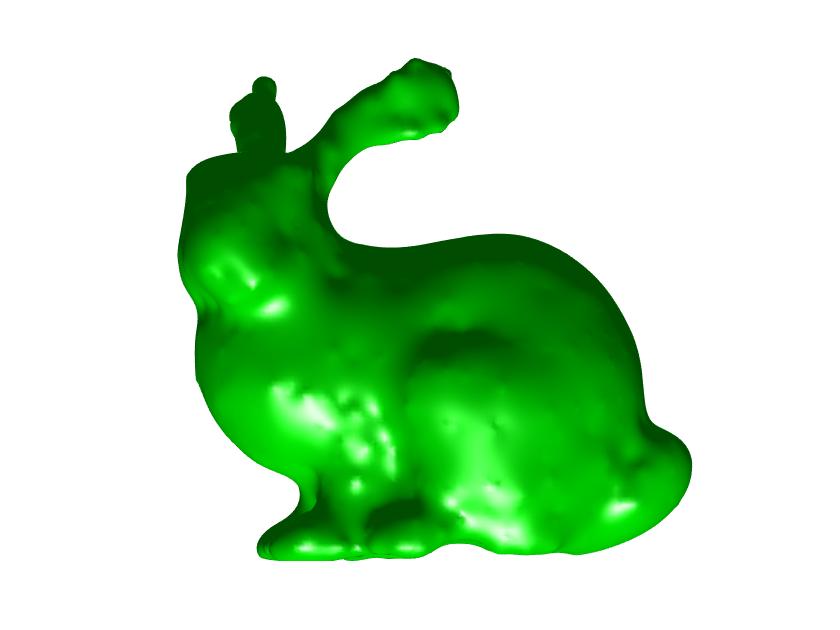}
\caption*{~~~~~~(b) level 1}
\end{minipage}%
}%
\subfigure{
\begin{minipage}[t]{0.25\linewidth}
\centering
\includegraphics[width=1.8in]{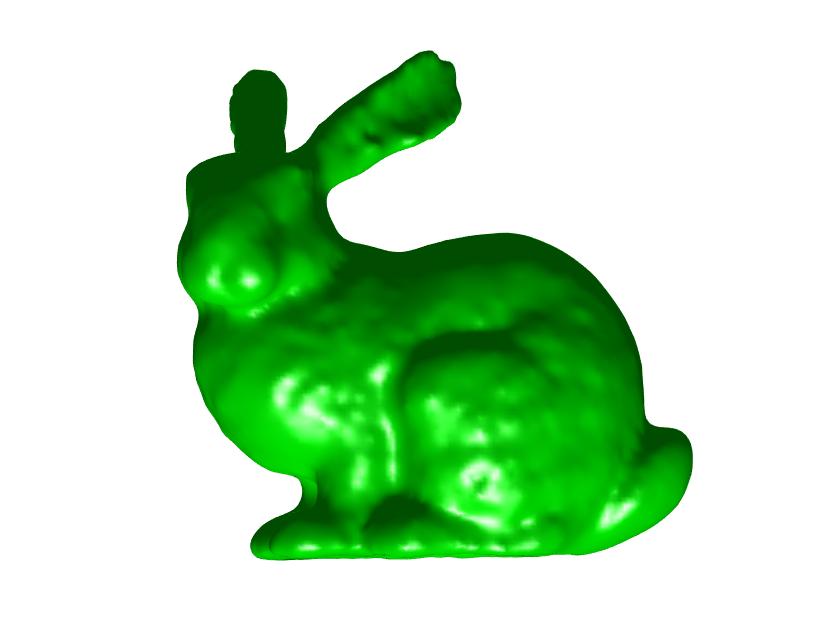}
\caption*{~~~~~~(c) level 3}
\end{minipage}
}%
\subfigure{
\begin{minipage}[t]{0.25\linewidth}
\centering
\includegraphics[width=1.8in]{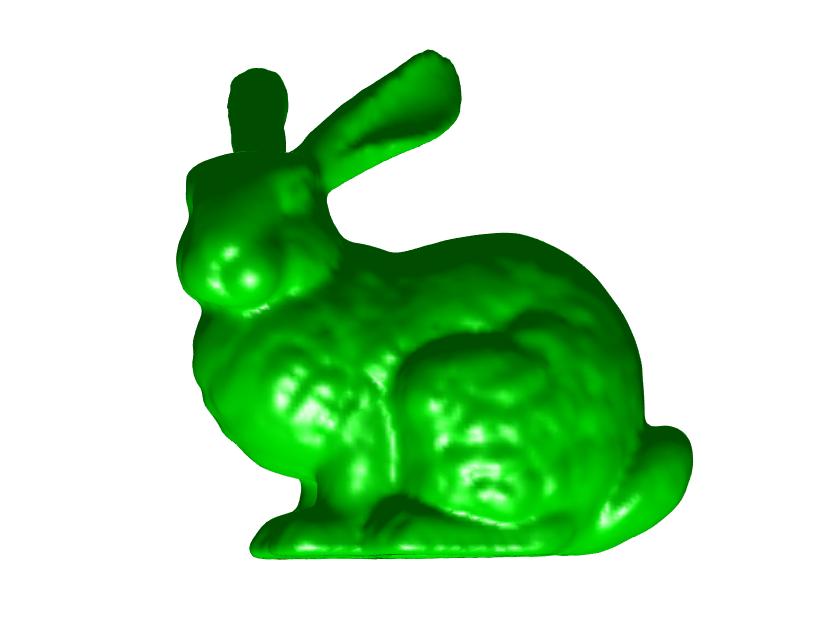}
\caption*{~~~~~~(d) level 5}
\end{minipage}
}%
\\
\subfigure{
\begin{minipage}[t]{0.25\linewidth}
\centering
\includegraphics[width=1.8in]{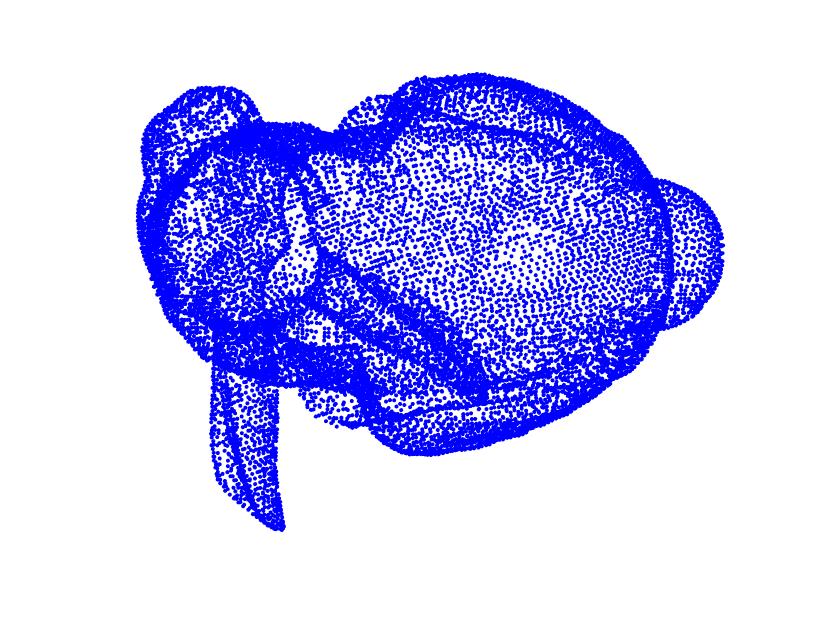}
\caption*{~~~~~~(e) scanning points}
\end{minipage}%
}%
\subfigure{
\begin{minipage}[t]{0.25\linewidth}
\centering
\includegraphics[width=1.8in]{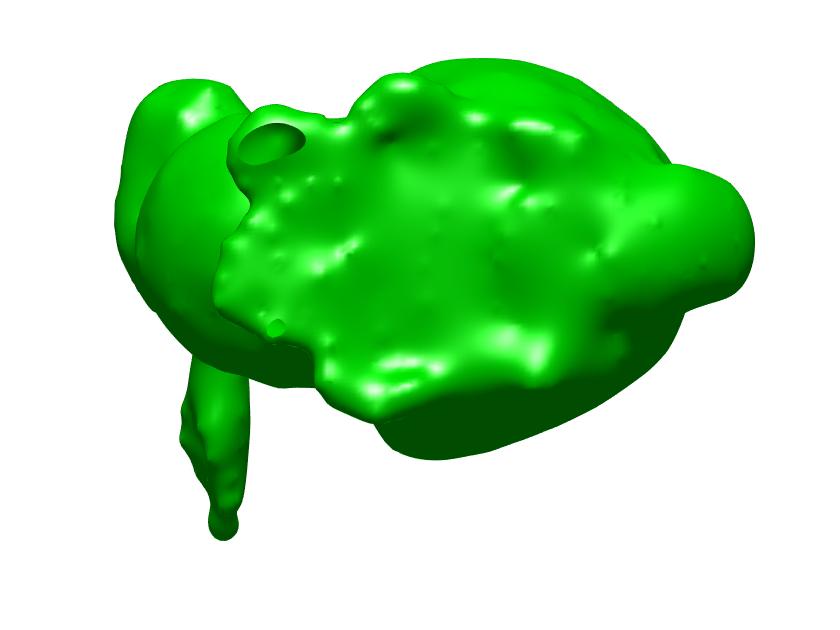}
\caption*{~~~~~~(f) level 1}
\end{minipage}%
}%
\subfigure{
\begin{minipage}[t]{0.25\linewidth}
\centering
\includegraphics[width=1.8in]{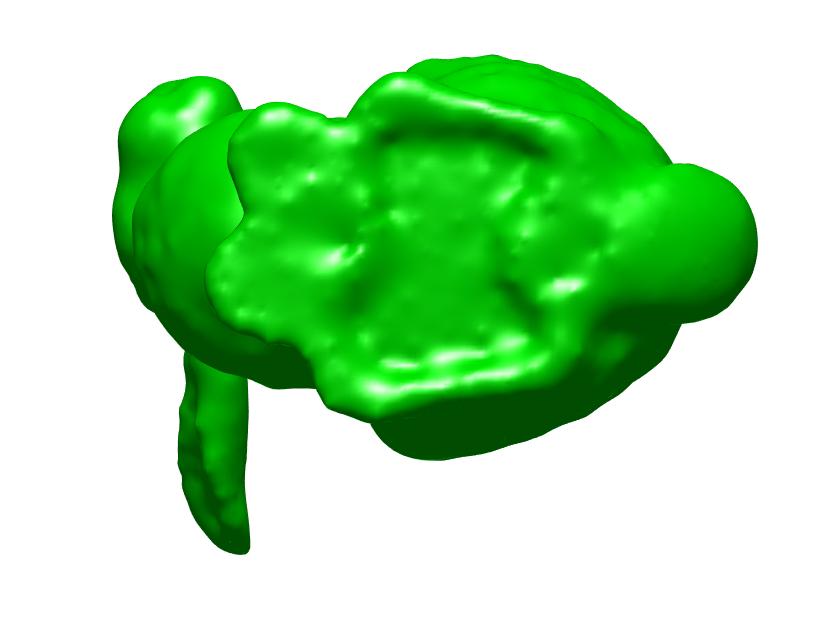}
\caption*{~~~~~~(g) level 3}
\end{minipage}
}%
\subfigure{
\begin{minipage}[t]{0.25\linewidth}
\centering
\includegraphics[width=1.8in]{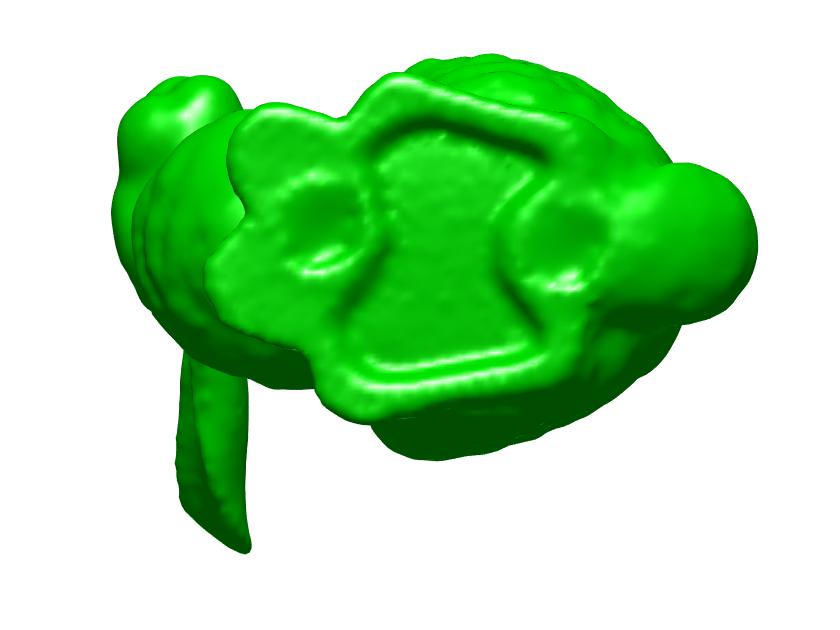}
\caption*{~~~~~~(h) level 5}
\end{minipage}
}%
\caption{The plots of Stanford bunny (front view:(a)-(d),bottom view:(e)-(h)) scanning points and the reconstruction results of H-RBFs method at different levels.}\label{t5}
\end{figure}
\begin{figure}[H]
  \centering
  \begin{minipage}{0.5\textwidth}
    \centering
    \includegraphics[width=\textwidth]{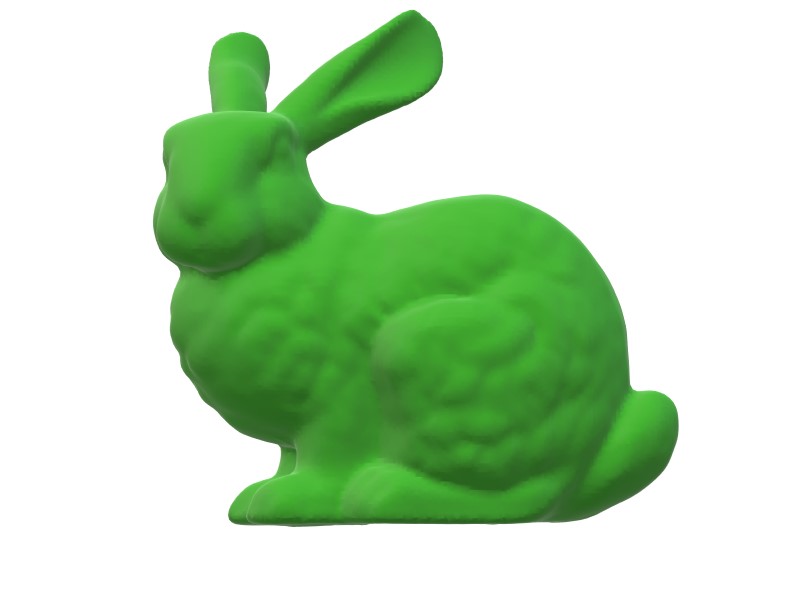}
  \end{minipage}\hfill
  \begin{minipage}{0.5\textwidth}
    \centering
    \includegraphics[width=\textwidth]{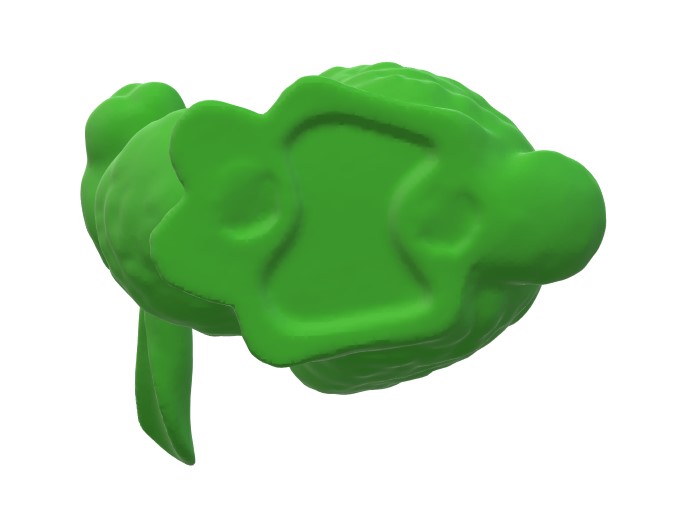}
  \end{minipage}\\
    \begin{minipage}{0.5\textwidth}
    \centering
    \includegraphics[width=\textwidth]{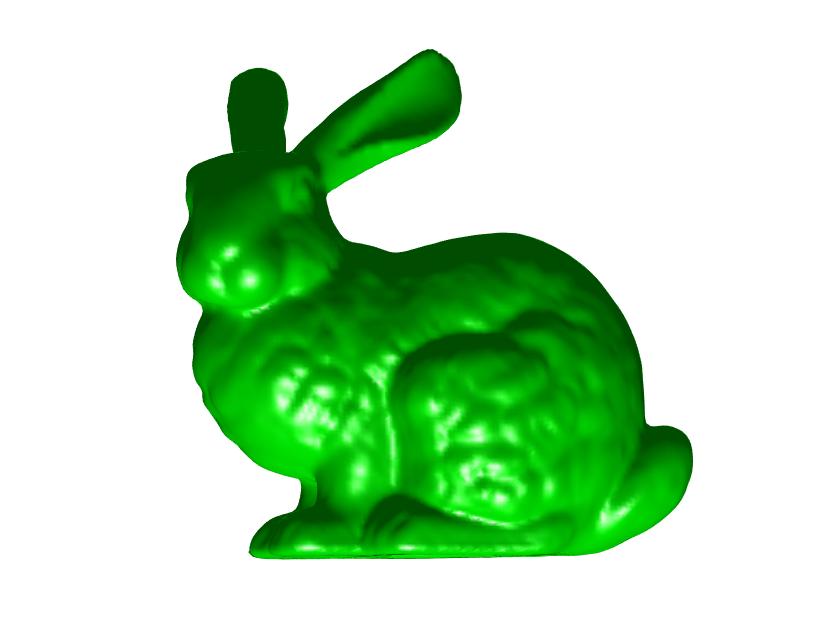}
  \end{minipage}\hfill
  \begin{minipage}{0.5\textwidth}
    \centering
    \includegraphics[width=\textwidth]{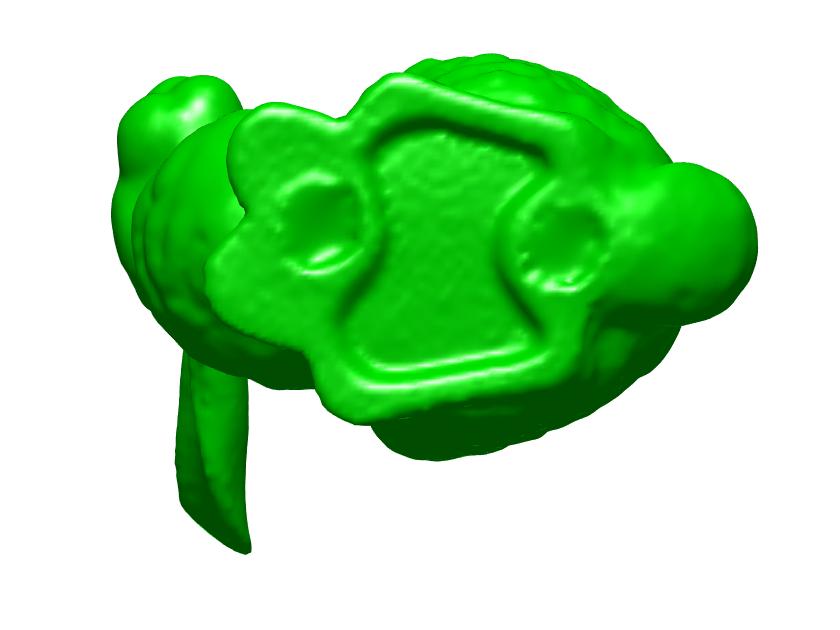}
  \end{minipage}
  \caption{Meshlab software surface reconstruction result under the original data set (top) and H-RBFs method reconstruction result on level 6 (bottom).}
  \label{t6}
\end{figure}
\par Six levels of nested point sets are constructed, in which level 1 point set has 562 surface points and level 6 point set has 17974 surface points. As shown in Fig.~\ref{t5}, reconstruction results for Stanford bunny on levels 1, 3, and 5 are exhibited, respectively. Figs.~\ref{t5}(b)-\ref{t5}(d) show the front view of the Stanford bunny and the bottom view is exhibited in Figs.~\ref{t5}(f)-\ref{t5}(h). It can be seen from Fig.~\ref{t5} that the basic shape of the Stanford bunny can only be vaguely seen on level 1, while the basic features can be clearly depicted on level 5. Meanwhile, the H-RBFs method can interpolate the bottom hole well as the level increases. Fig.~\ref{t6} exhibits the surface reconstruction result by using Meshlab software under the original data set and H-RBFs method on level 6, where the original data set has 35947 surface points. By using the surface reconstruction result of Meshlab software as a reference and comparing with the reconstruction result on level 6, we can find that the H-RBFs method can clearly reconstruct the local features of the Stanford bunny, and the hole at the bottom is well interpolated.
\subsection{Armadillo}
\begin{figure}[H]
  \centering
  \begin{minipage}{0.3\textwidth}
    \centering
   \includegraphics[width=2.5in]{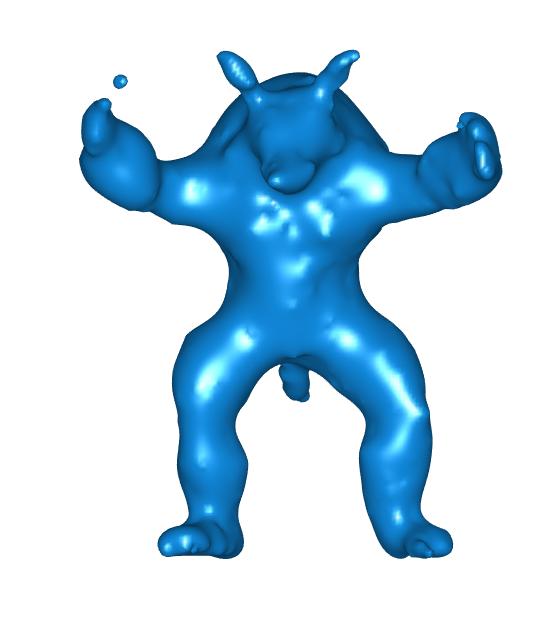}
    \caption*{~~~~~~~~~~~~~~~(a) level 1}
  \end{minipage}\hfill
    \begin{minipage}{0.3\textwidth}
    \centering
   \includegraphics[width=2.5in]{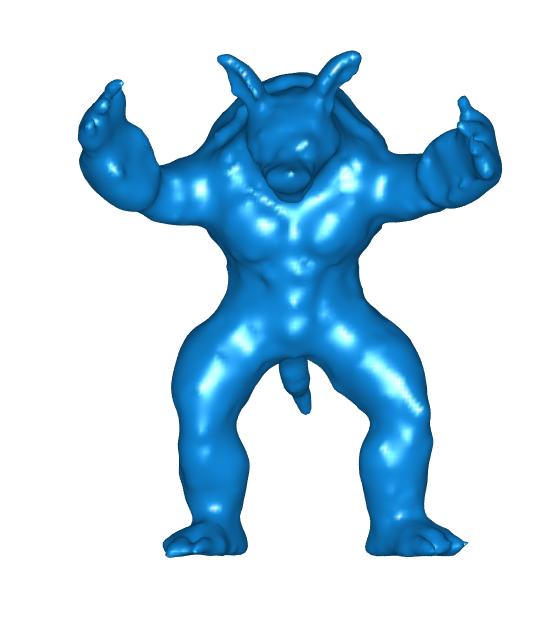}
    \caption*{~~~~~~~~~~~~~~~(b) level 3}
  \end{minipage}\hfill
  \begin{minipage}{0.3\textwidth}
    \centering
   \includegraphics[width=2.5in]{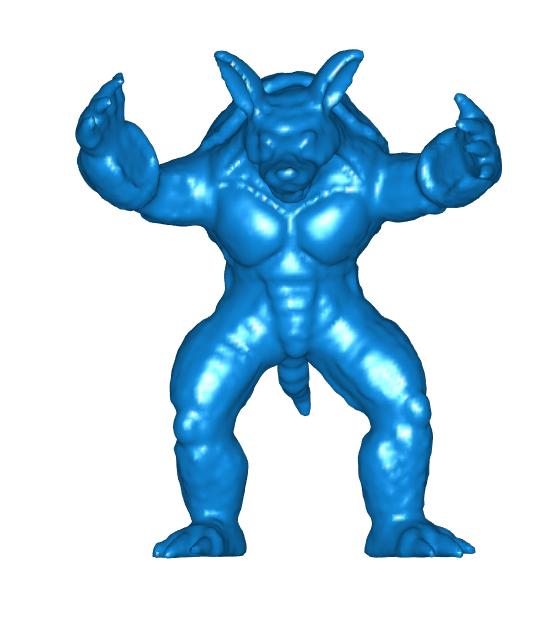}
    \caption*{~~~~~~~~~~~~~~~(c) level 6}
  \end{minipage}\hfill
  \\
  \begin{minipage}{0.3\textwidth}
    \centering
   \includegraphics[width=2.5in]{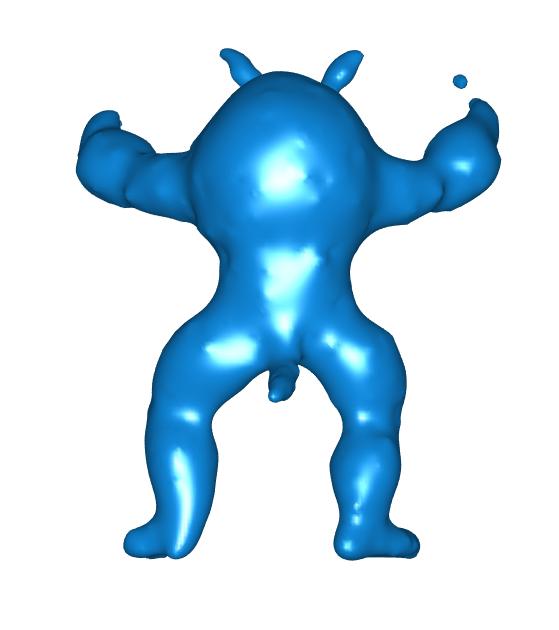}
  \caption*{~~~~~~~~~~~~~~~(d) level 1}
  \end{minipage}\hfill
  \begin{minipage}{0.3\textwidth}
    \centering
   \includegraphics[width=2.5in]{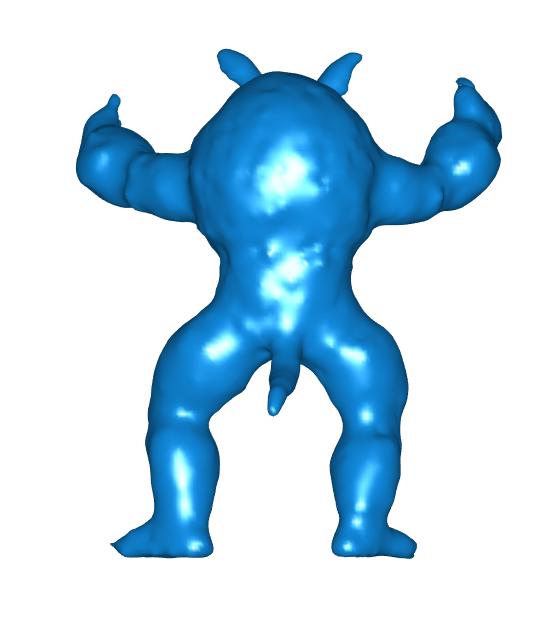}
  \caption*{~~~~~~~~~~~~~~~(e) level 3}
  \end{minipage}\hfill
  \begin{minipage}{0.3\textwidth}
    \centering
   \includegraphics[width=2.5in]{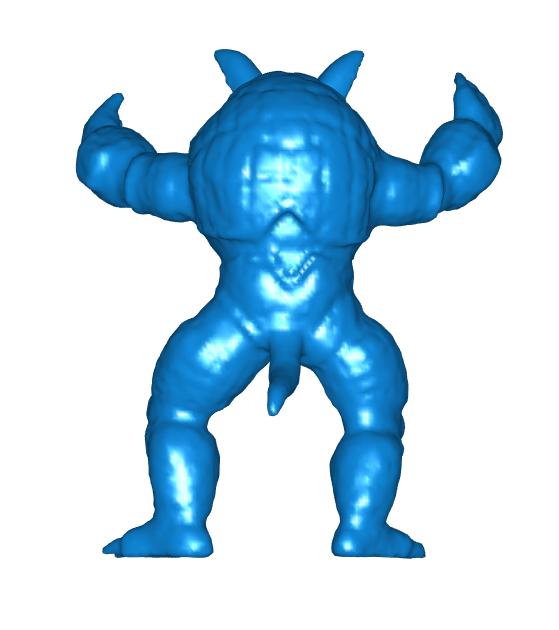}
  \caption*{~~~~~~~~~~~~~~~(f) level 6}
  \end{minipage}\hfill
  \caption{Reconstruction results of Stanford armadillo (front view:(a)-(c), rear view:(d)-(f)) with H-RBFs at different levels.}
  \label{t7}
\end{figure}
\par The reconstruction of the classic Stanford armadillo is considered. Due to the large size of the original point set, we shrink the original scan point coordinates 100 times and the initial shape parameter is $\varepsilon_{0}=0.7$. The extended distance is chosen to be $\frac{d_{min}}{250}$. We also construct a nested set of six levels, where the level 1 point set has 451 points and the level 6 point set has 14415 surface points.
\par As shown in Fig.~\ref{t7}, the reconstruction results of the H-RBFs method for Stanford armadillo on levels 1, 3, and 6 are exhibited, respectively. Figs.~\ref{t7}(a)-\ref{t7}(c) exhibit the front view of the Stanford armadillo and the rear view is exhibited in Figs.~\ref{t7}(d)-\ref{t7}(f). It can be seen from Fig.~\ref{t7} that the basic shape of the Stanford armadillo can only be vaguely seen on level 1. Meanwhile, it can reflect the basic shape of the Stanford armadillo on level 3, but it cannot clearly depict the local features of the armadillo skin. When reconstruction by utilizing the H-RBFs method on level 6, we can find that the H-RBFs method can clearly reconstruct local features such as skin and hands.
\subsection{Dragon}
\par Next, we consider an implicit surface reconstruction of a more complicated Stanford Dragon. Similarly, the initial shape parameter is $\varepsilon_{0}=0.7$. However, the original scan point coordinates, which include 437645 surface points, enlarge by a factor of 10, and the extended distance is chosen to be $\frac{d_{min}}{400}$. We also construct a nested set of six levels, where level 1 point set has 595 points, and level 6 point set has 19022 surface points.
\begin{figure}[H]
\centering
\subfigure{
\begin{minipage}[t]{0.25\linewidth}
\centering
\includegraphics[width=1.8in]{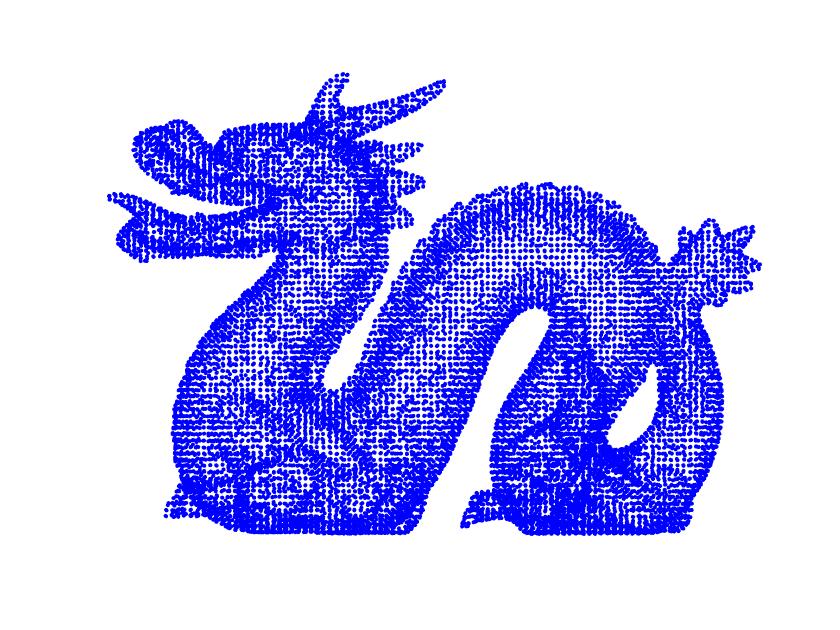}
\caption*{~~~~~~(a) scanning points}
\end{minipage}%
}%
\subfigure{
\begin{minipage}[t]{0.25\linewidth}
\centering
\includegraphics[width=1.8in]{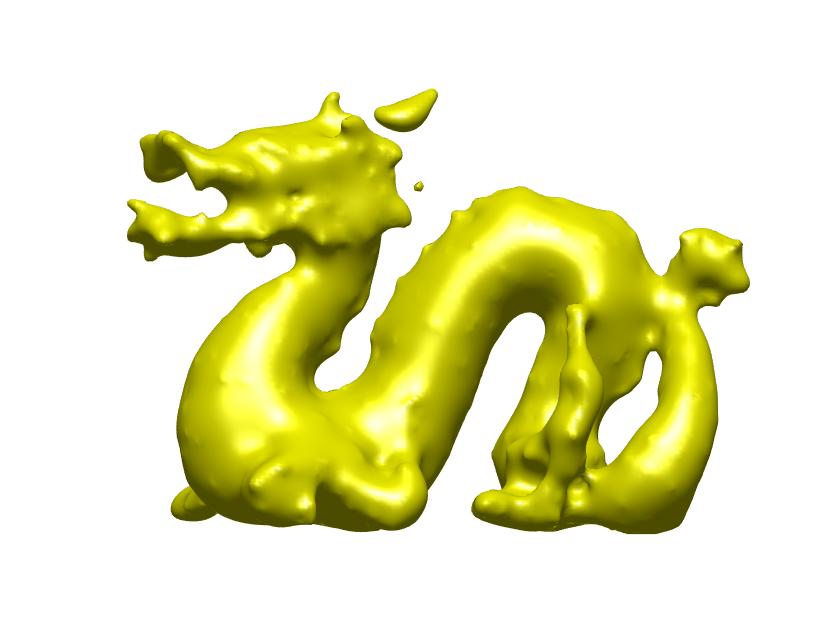}
\caption*{~~~~~~(b) level 1}
\end{minipage}%
}%
\subfigure{
\begin{minipage}[t]{0.25\linewidth}
\centering
\includegraphics[width=1.8in]{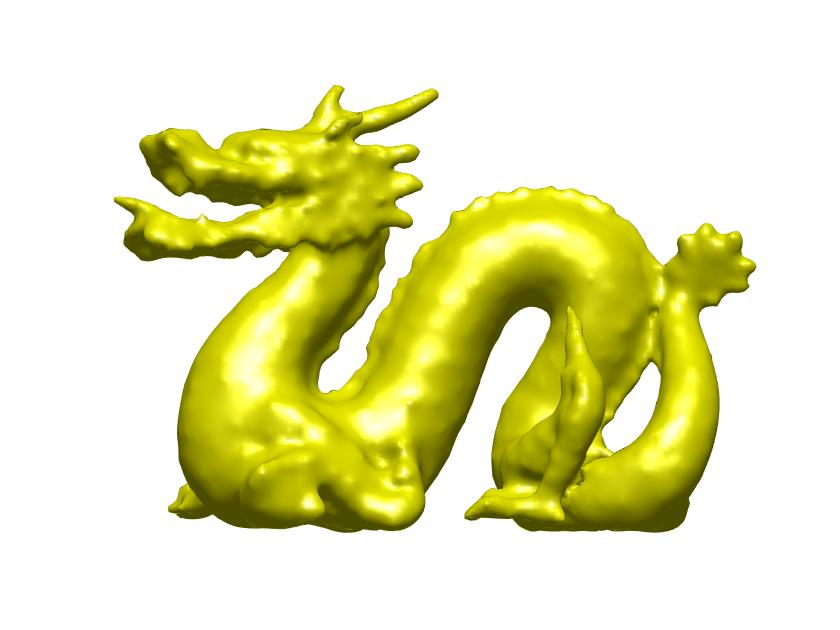}
\caption*{~~~~~~(c) level 3}
\end{minipage}
}%
\subfigure{
\begin{minipage}[t]{0.25\linewidth}
\centering
\includegraphics[width=1.8in]{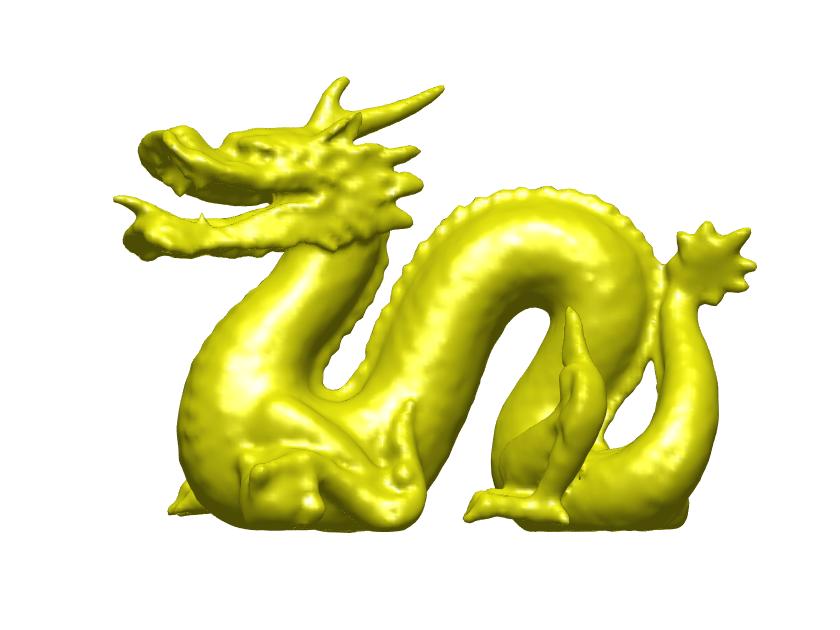}
\caption*{~~~~~~(d) level 5}
\end{minipage}
}%
\\
\subfigure{
\begin{minipage}[t]{0.25\linewidth}
\centering
\includegraphics[width=1.8in]{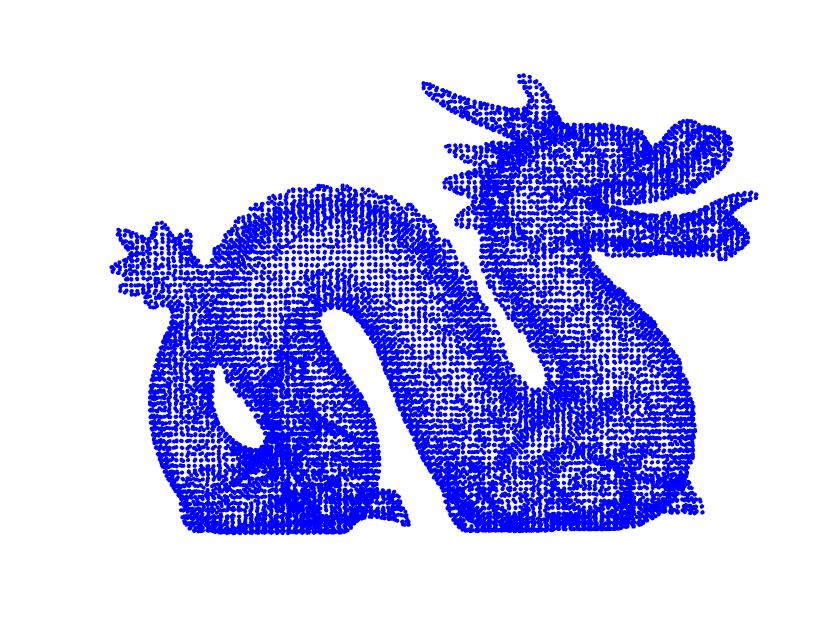}
\caption*{~~~~~~(e) scanning points}
\end{minipage}%
}%
\subfigure{
\begin{minipage}[t]{0.25\linewidth}
\centering
\includegraphics[width=1.8in]{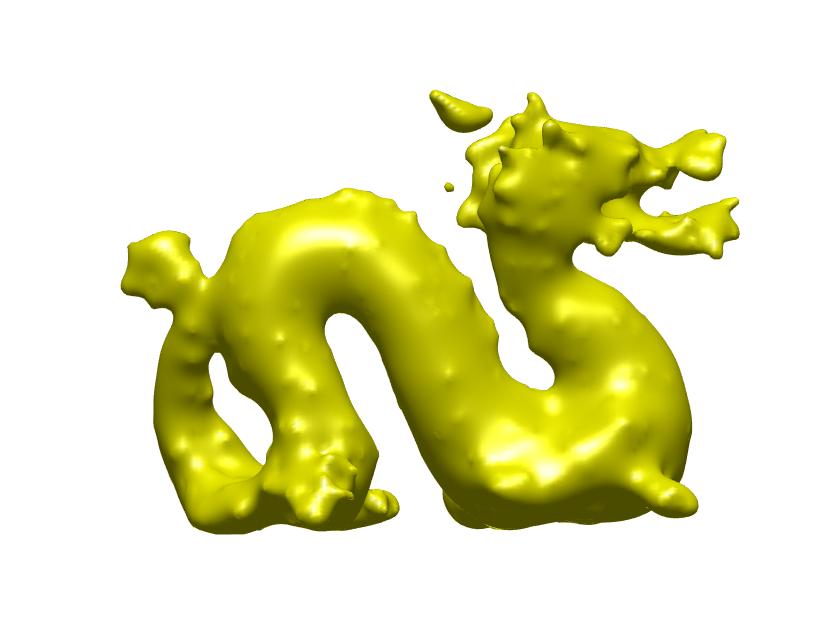}
\caption*{~~~~~~(f) level 1}
\end{minipage}%
}%
\subfigure{
\begin{minipage}[t]{0.25\linewidth}
\centering
\includegraphics[width=1.8in]{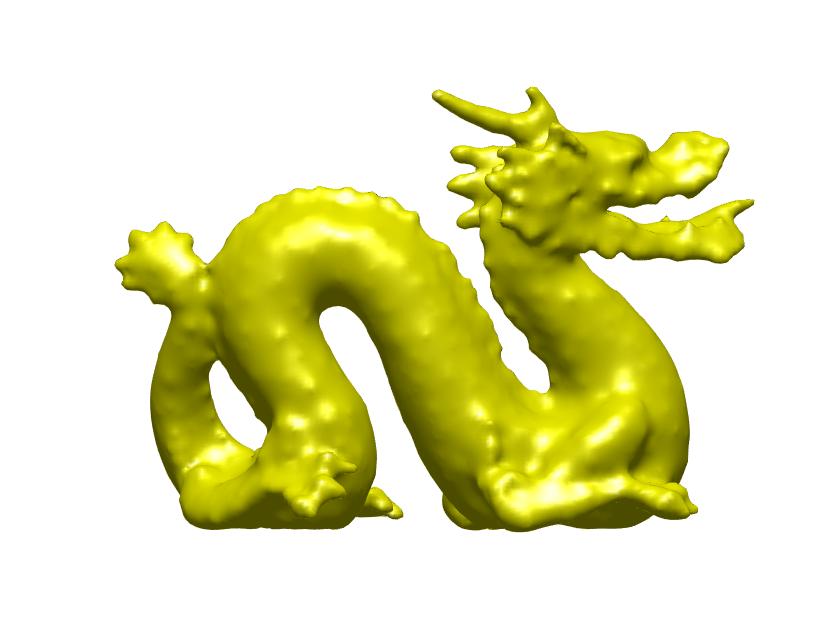}
\caption*{~~~~~~(g) level 3}
\end{minipage}
}%
\subfigure{
\begin{minipage}[t]{0.25\linewidth}
\centering
\includegraphics[width=1.8in]{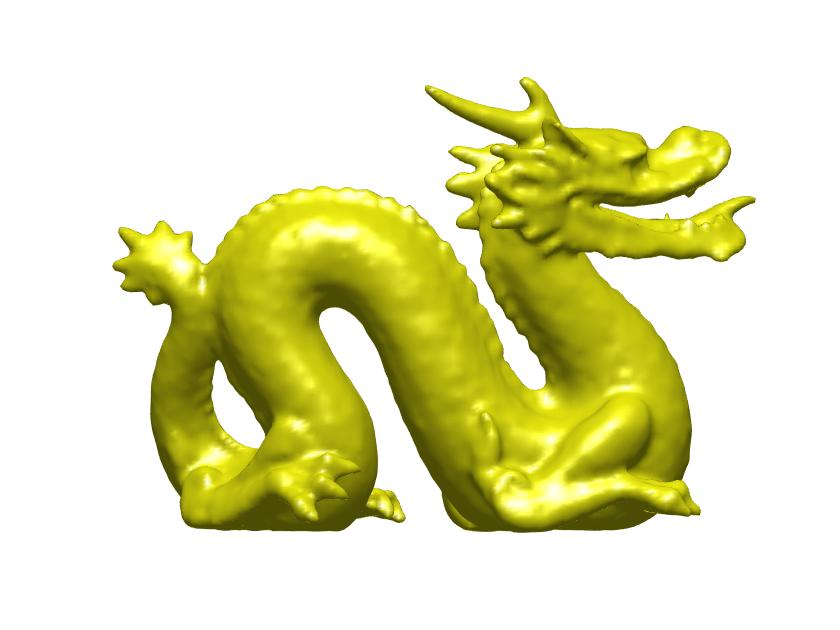}
\caption*{~~~~~~(h) level 5}
\end{minipage}
}%
\caption{The plots of Stanford dragon (front view:(a)-(d), rear view:(e)-(h)) scanning points and the reconstruction results of H-RBFs method at different levels.}\label{t8}
\end{figure}
\par As shown in Fig.~\ref{t8}, the reconstruction results of the H-RBFs method for Stanford dragon on levels 1, 3, and 5 are exhibited, respectively. Figs.~\ref{t8}(b)-\ref{t8}(d) exhibit the front view of the Stanford dragon and the rear view is exhibited in Figs.~\ref{t8}(f)-\ref{t8}(h). It can be found from the Fig.~\ref{t8} that the basic shape of the Stanford dragon can only be vaguely seen on level 1. Meanwhile, it can reflect the basic shape of the Stanford dragon on level 3, but it cannot clearly depict the local features of the dragon scale. When reconstruction by utilizing H-RBFs method on level 5, the information of dragon scales can be characterized.
\begin{figure}[H]
  \begin{minipage}{0.5\textwidth}
    \hspace{-1.5cm}
   \includegraphics[width=4in]{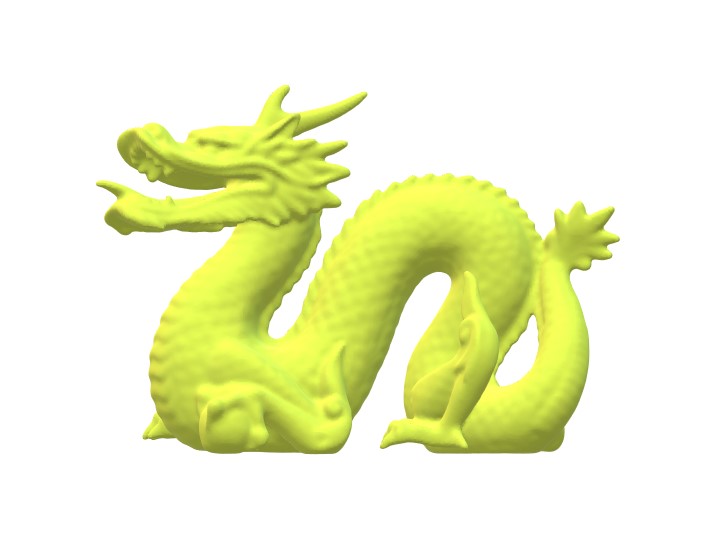}
  \end{minipage}\hfill
    \begin{minipage}{0.5\textwidth}
    \hspace{-0.5cm}
   \includegraphics[width=4in]{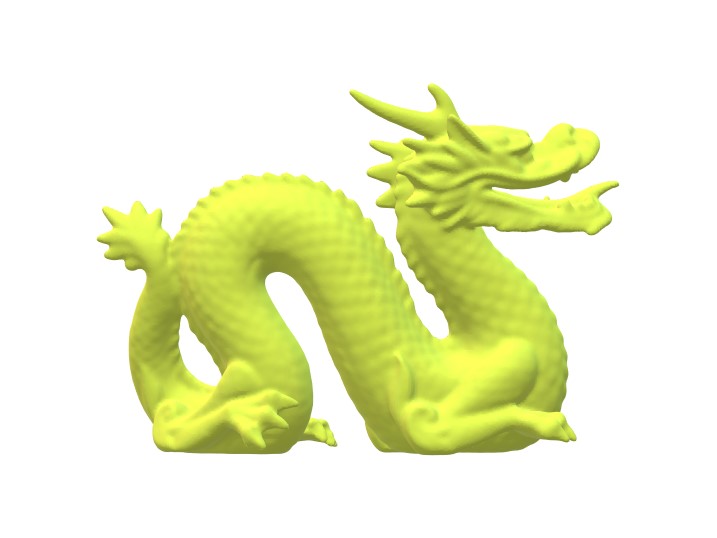}
  \end{minipage}
  \\
    \begin{minipage}{0.5\textwidth}
      \hspace{-1.5cm}
   \includegraphics[width=4in]{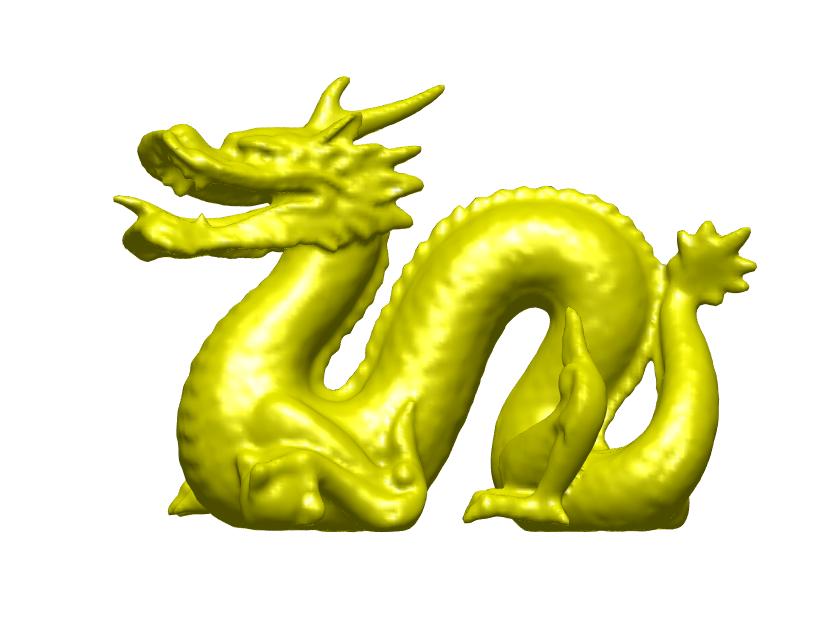}
  \end{minipage}\hfill
    \begin{minipage}{0.5\textwidth}
    \hspace{-0.5cm}
   \includegraphics[width=4in]{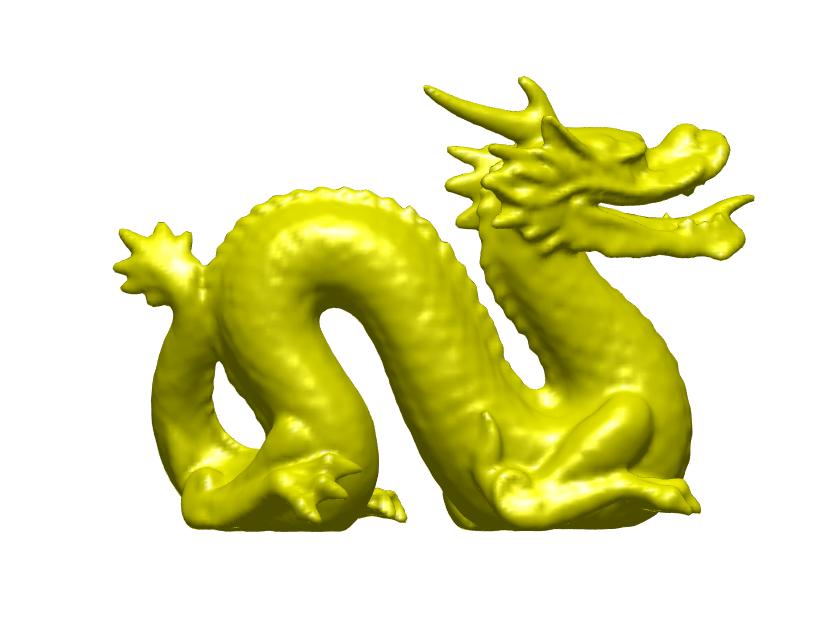}
  \end{minipage}\hfill
  \caption{The surface reconstruction results of Meshlab software under the original data set (top) and H-RBFs method on level 6 (bottom).}
  \label{t9}
\end{figure}
\par The surface reconstruction result by utilizing Meshlab software under the original data set and H-RBFs method on level 6 are shown in Fig.~\ref{t9}, where the original data set has 437645 surface points. By utilizing the surface reconstruction results of Meshlab software as a reference and comparing with the reconstruction result on level 6, we can find that the H-RBFs method can clearly reconstruct local features such as sharp corners and teeth, and there is no visual difference in the H-RBFs reconstruction result compared to the reference result, and the sharp dragon's horn section can be reproduced nicely.
\subsection{Happy Buddha}
\par In this experiment, we consider an implicit surface reconstruction of a more challenging Stanford happy buddha. Similarly, the initial shape parameter is $\varepsilon_{0}=0.7$. However, the original scan point coordinates, which include 543652 surface points, enlarge by a factor of 7, and the extended distance is chosen to be $\frac{d_{min}}{300}$. We also construct a nested set of six levels, where the level 1 point set has 567 points and the level 6 point set has 18122 surface points.
\begin{figure}[H]
\hspace{-2cm}{
\begin{minipage}{0.33\textwidth}
\includegraphics[width=3.2in]{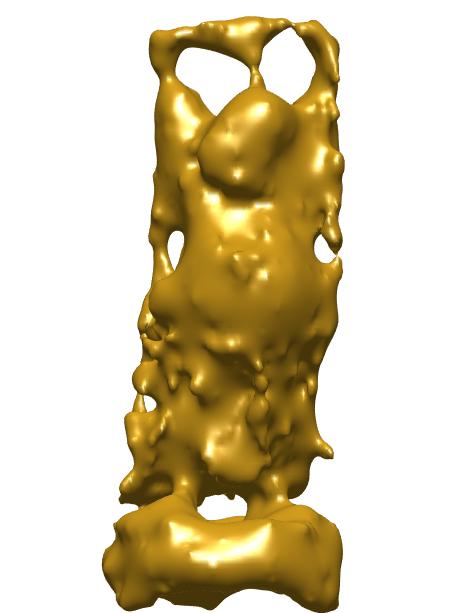}
\caption*{~~~~~~~~~~~~~~~(a) level 1}
\end{minipage}\hfill
\begin{minipage}{0.33\textwidth}
\includegraphics[width=3.2in]{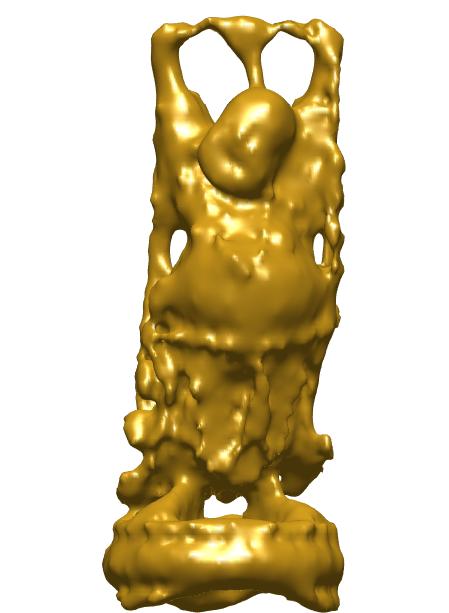}
\caption*{~~~~~~~~~~~~~~~(b) level 3}
\end{minipage}\hfill
\begin{minipage}{0.33\textwidth}
\includegraphics[width=3.2in]{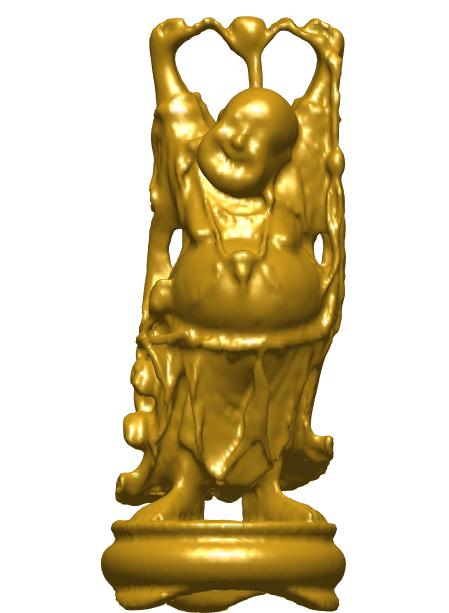}
\caption*{~~~~~~~~~~~~~~~(c) level 6}
\end{minipage}}
\end{figure}
\vspace{-0.5cm}
\begin{figure}[H]
\hspace{-2cm}{
\begin{minipage}{0.33\textwidth}
\includegraphics[width=3.2in]{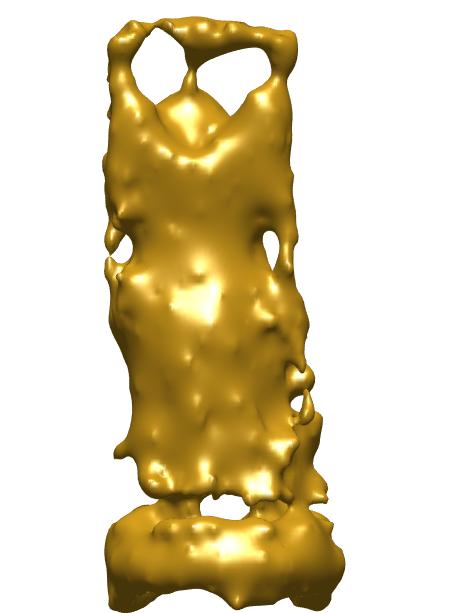}
\caption*{~~~~~~~~~~~~~~~(d) level 1}
\end{minipage}\hfill
\begin{minipage}{0.33\textwidth}
\includegraphics[width=3.2in]{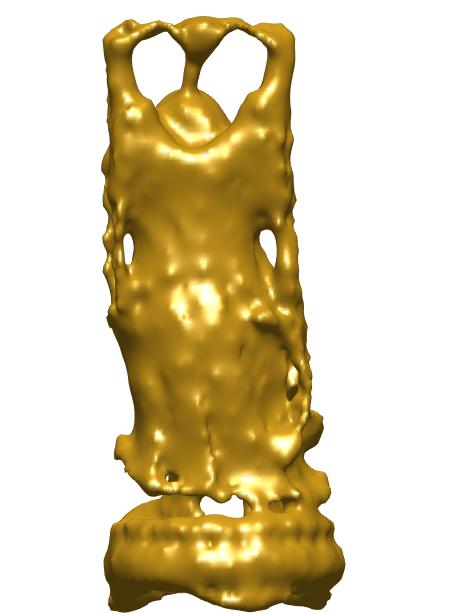}
\caption*{~~~~~~~~~~~~~~~(e) level 3}
\end{minipage}\hfill
\begin{minipage}{0.33\textwidth}
\includegraphics[width=3.2in]{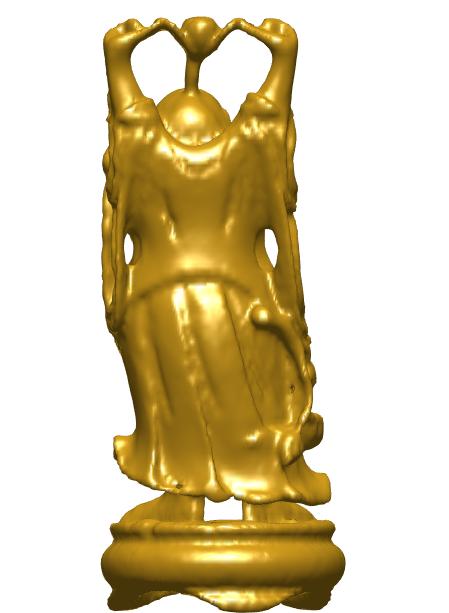}
\caption*{~~~~~~~~~~~~~~~(f) level 6}
\end{minipage}}
\caption{Reconstruction results of Stanford happy buddha (front view:(a)-(c), rear view:(d)-(f)) with H-RBF at different levels.}
\label{t10}
\end{figure}
\par The reconstruction results of the H-RBFs method for Stanford happy buddha on levels 1, 3, and 6 are exhibited in Fig.~\ref{t10}, respectively. The front view of the happy buddha is exhibited in Figs.~\ref{t10}(a)-\ref{t10}(c) and Figs.~\ref{t10}(d)-\ref{t10}(f) show the rear view. It can be seen from Fig.~\ref{t10} that the outline of the Stanford happy buddha can only be vaguely seen on level 1. Because the happy buddha surface is more complicated, local features such as clothing and necklaces cannot be portrayed well on level 3. However, by comparing the reconstruction result on level 6 with the reconstruction result on level 3, it can be found that the local information of happy buddha such as clothing and necklaces can be characterized.
\subsection{Skull}
\par Implicit surface reconstruction can also be widely used in the field of medical imaging. The reconstruction of bone structure in medical images is conducive to the quantitative evaluation of bone related lesions and abnormalities, as well as the detection and monitoring of bone deformities, such as osteoporosis and joint degeneration. Herein, the reconstruction of the classic human skull is first considered. Due to the large size of the original point set, we shrink the original scan point coordinates 25 times and the initial shape parameter is $\varepsilon_{0}=0.7$. The extended distance is chosen to be $\frac{d_{min}}{300}$. We construct a nested set of six levels, where the level 1 point set has 626 points and the level 6 point set has 20002 surface points.
\begin{figure}[H]
  \begin{minipage}{0.5\textwidth}
  \vspace{-12.35cm}\hspace{-1cm}
   \includegraphics[width=4in]{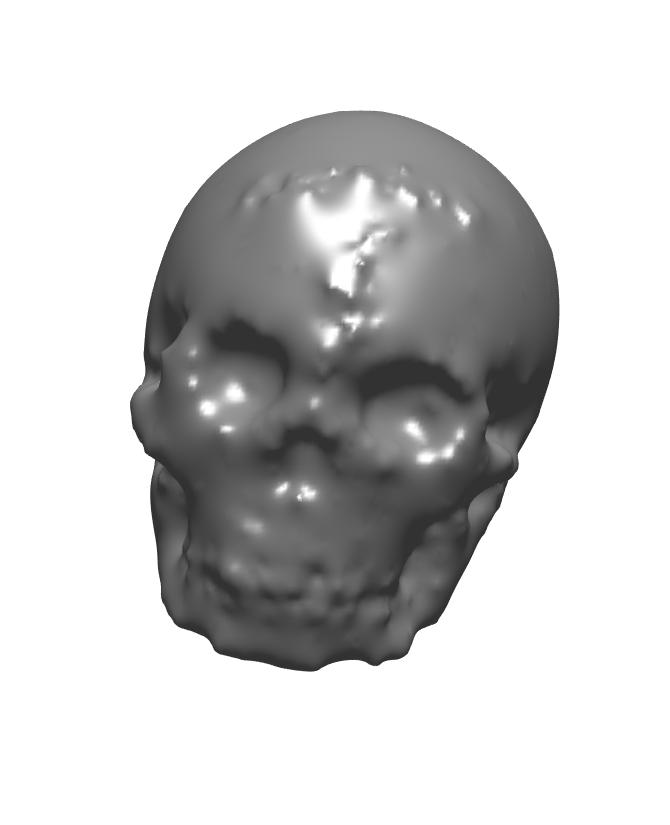}
  \end{minipage}\hfill
  \begin{minipage}[b]{0.5\textwidth}
  \hspace{-0.6cm}
   \includegraphics[width=4in]{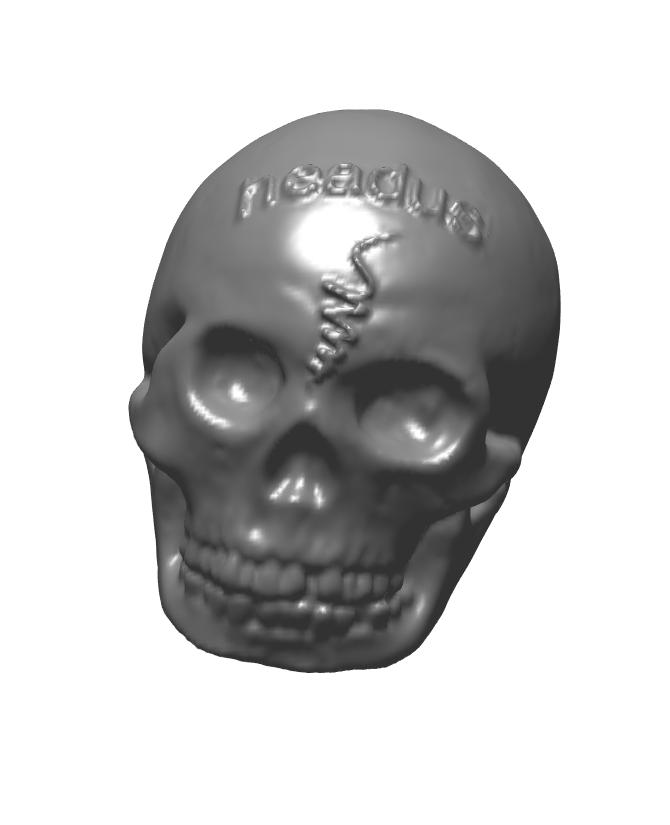}
  \end{minipage}
  \vspace{-2.5cm}
  \caption{Reconstruction results of skull with H-RBFs on level 1 (left) and level 6 (right).}
  \label{t11}
\end{figure}
\par As shown in Fig.~\ref{t11}, the reconstruction results of the H-RBFs method for the human skull on levels 1 and 6 are exhibited, respectively. It can be seen from Fig.~\ref{t11} that basic shape of the human skull can only be vaguely seen on level 1, but it cannot clearly depict the local features such as teeth and letter-marking. When reconstruction by utilizing H-RBFs method on level 6, the information of human skull such as teeth and letter-marking can be characterized.
\subsection{Vertebra}
\par Next, we consider an implicit surface reconstruction of a more complicated vertebra. Similarly, the initial shape parameter is $\varepsilon_{0}=0.7$. However, the original scan point coordinates, which include 17299 surface points, shrink by a factor of 50, and the extended distance is chosen to be $\frac{d_{min}}{300}$. We also construct a nested set of six levels, where the level 1 point set has 541 points and the level 6 point set has 17299 surface points.
\par
\begin{figure}[H]
  \centering
  \begin{minipage}{0.33\textwidth}
    \hspace{0.6cm}
    \includegraphics[width=\textwidth]{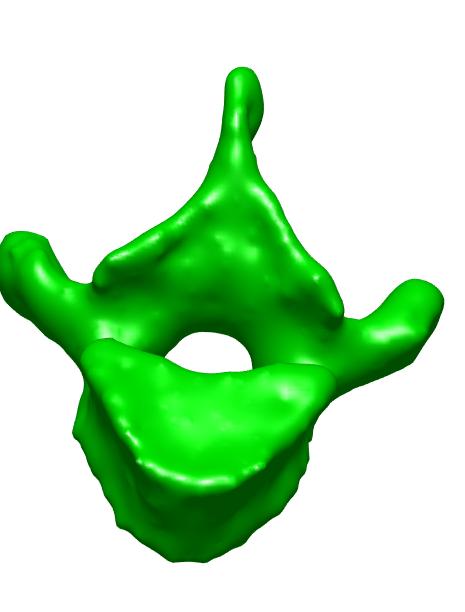}
  \end{minipage}\hfill
  \begin{minipage}{0.33\textwidth}
    \hspace{0.99cm}
    \includegraphics[width=\textwidth]{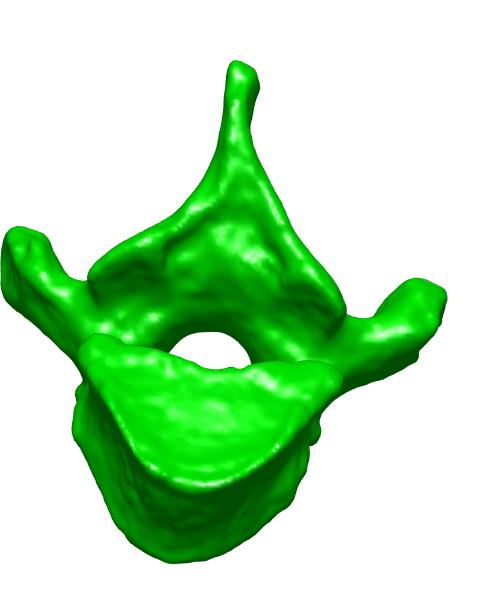}
  \end{minipage}\hfill
    \begin{minipage}{0.34\textwidth}
    \hspace{0.6cm}
    \includegraphics[width=2.4in]{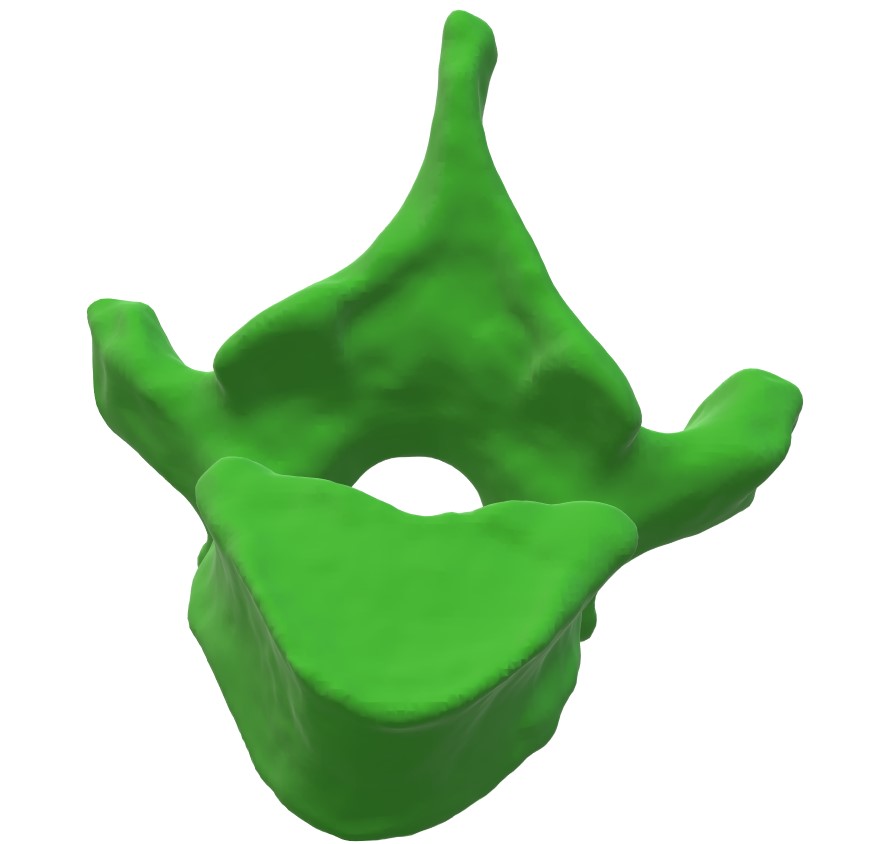}
  \end{minipage}
  \caption{Meshlab software surface reconstruction results (right) and H-RBFs method reconstruction results on level 1 (left) and level 6 (mid).}
  \label{t12}
\end{figure}

 The surface reconstruction result of the vertebra by utilizing Meshlab software under the original data set and H-RBFs method reconstruction results on levels 1 and 6 are shown in Fig.~\ref{t12}, where the original data set is also the same as the point on level 6. It can be seen from Fig.~\ref{t12} that the basic shape of the vertebra can only be vaguely seen on level 1. However, when reconstruction by utilizing H-RBFs method on level 6, the local information of the vertebra can be characterized. Meanwhile, by utilizing the Meshlab software surface reconstruction result as a reference and comparing with the reconstruction result on level 6, we can find that the H-RBFs method can clearly reconstruct the local features without visual differences.
\subsection{Mannequin}
\par Implicit surface reconstruction can also be widely used in the fields of face analysis and recognition.  Meanwhile, by transforming the discrete face image data into a continuous surface model, more accurate and continuous face surface structure information can be obtained. Herein, we focus on the application of the H-RBFs method to reconstruct implicit surfaces in face recognition. Due to the large size of the original point set, we shrink the original scan point coordinates 300 times and the initial shape parameter is $\varepsilon_{0}=0.7$. The extended distance is chosen to be $\frac{d_{min}}{300}$. A nested set of six levels is constructed, which satisfied that the level 1 point set has 451 points and the level 6 point set has 14415 surface points.
\par
\begin{figure}[H]
\hspace{-2cm}{
\begin{minipage}{0.33\textwidth}
\includegraphics[width=3.0in]{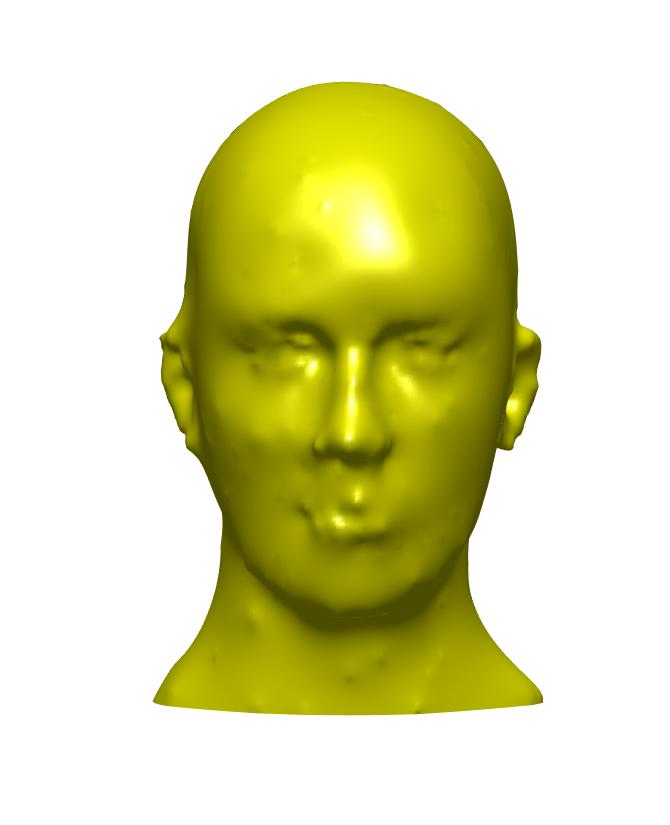}
\caption*{~~~~~~~~~~~~~~~(a) level 1}
\end{minipage}\hfill
\begin{minipage}{0.33\textwidth}
\includegraphics[width=3.0in]{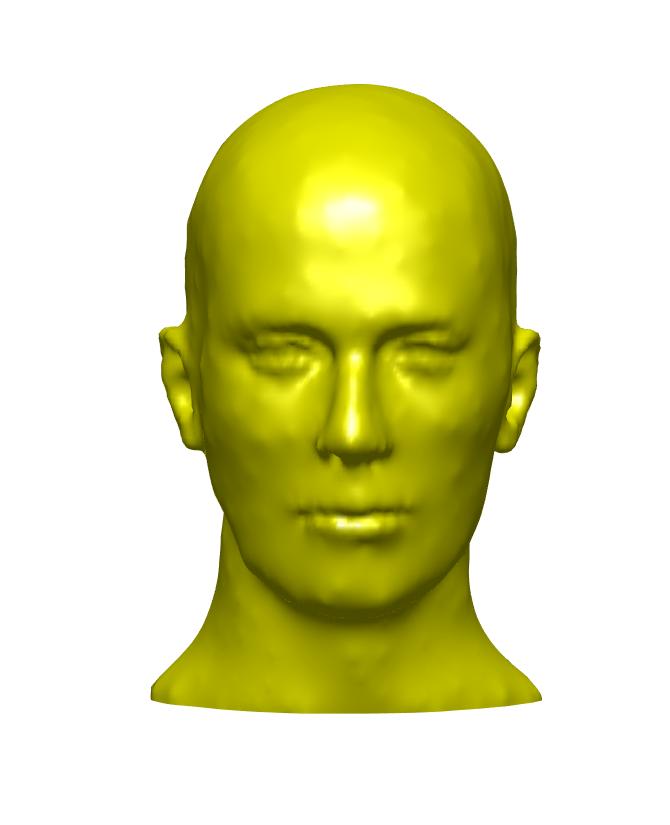}
\caption*{~~~~~~~~~~~~~~~(b) level 3}
\end{minipage}\hfill
\begin{minipage}{0.33\textwidth}
\includegraphics[width=3.0in]{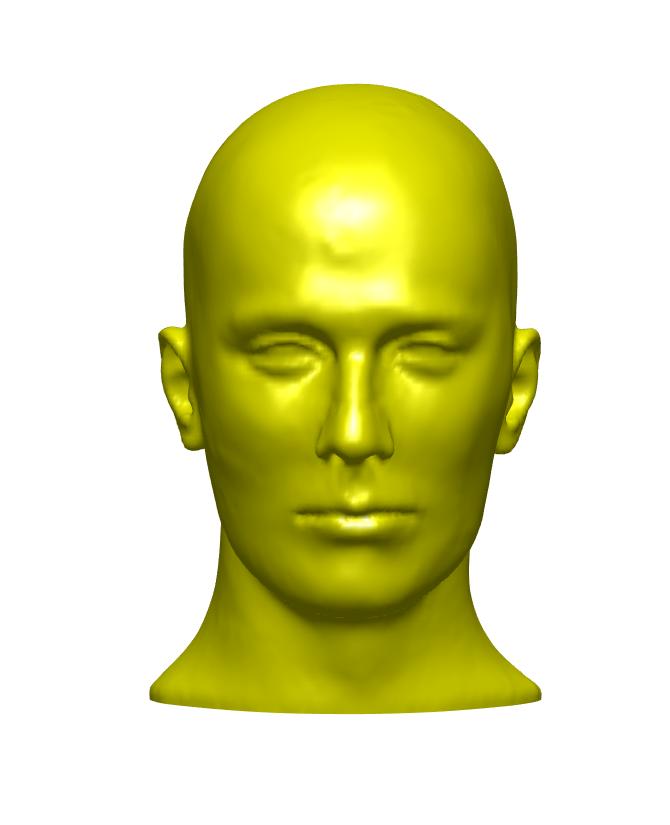}
\caption*{~~~~~~~~~~~~~~~(c) level 6}
\end{minipage}}
\caption{Reconstruction results of mannequin (front view:(a)-(c), rear view:(d)-(f)) with H-RBFs at different levels.}
\label{t13}
\end{figure}

 The reconstruction results of the H-RBFs method for mannequin on levels 1, 3, and 6 are exhibited in Fig.~\ref{t13}, respectively. It can be seen from the front view of the mannequin that the outline of the mannequin can only be vaguely seen on level 1, and ears and mouth features cannot be reconstructed well. However, ears and mouth features can be reconstructed on level 3, but the surface is rough. When reconstruction by utilizing the H-RBFs method on level 6, the local features of mannequin such as ears, mouth and eyes can be characterized clearly.
\subsection{Hand}
\begin{figure}[H]
  \begin{minipage}{0.44\textwidth}
    \hspace{1cm}
\raisebox{0.18\height}{
    \includegraphics[width=3in]{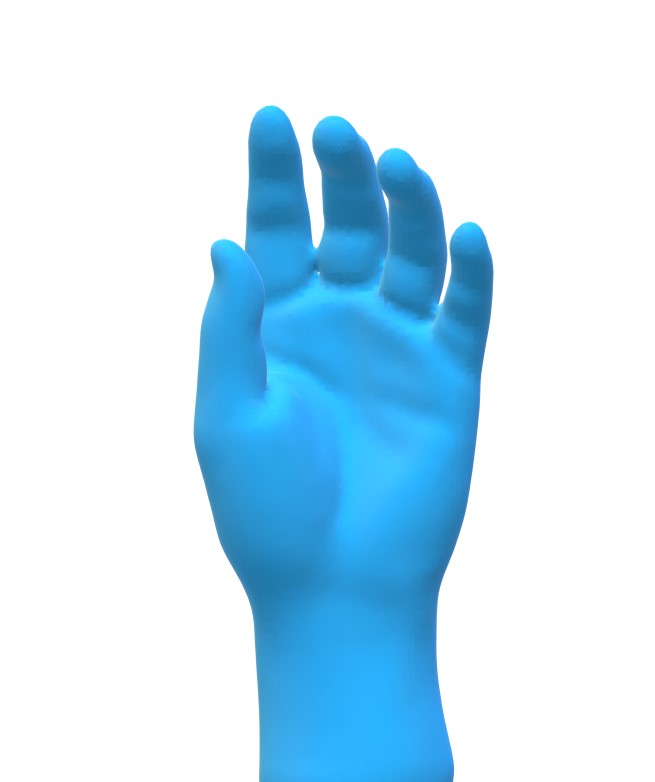}}
  \end{minipage}\hfill
  \begin{minipage}{0.44\textwidth}
    \hspace{-2cm}
    \includegraphics[width=3in]{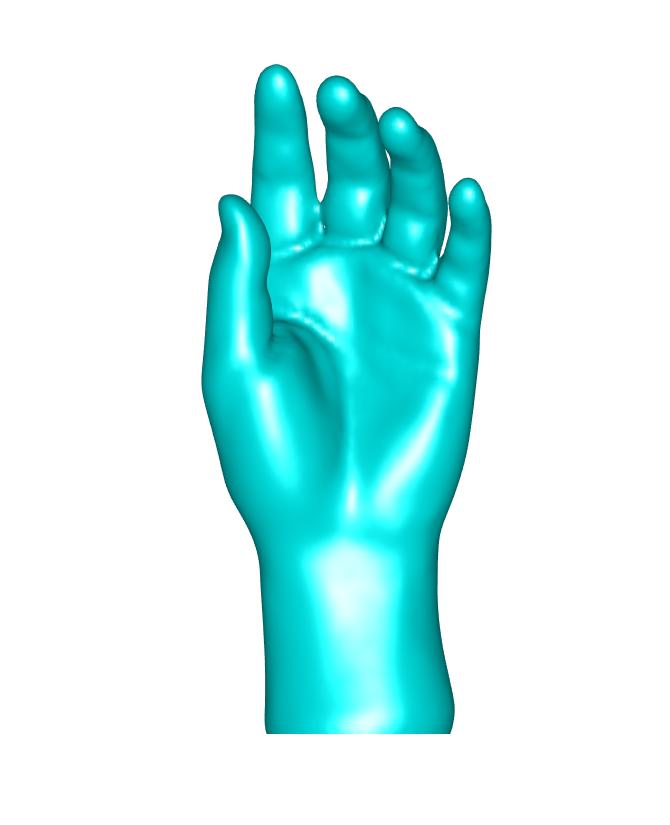}
  \end{minipage}
  \caption{Meshlab software surface reconstruction result (left) and H-RBFs method reconstruction result on level 6 (right).}
  \label{t14}
\end{figure}
\par Herein, we focus on the application of the H-RBFs method to reconstruct implicit surfaces in human hand. The initial shape parameter is $\varepsilon_{0}=0.7$ and the extended distance is chosen to be $\frac{d_{min}}{300}$. A nested set of six levels is constructed, which satisfied that level 6 point set has 9488 surface points. The surface reconstruction result of the human hand by utilizing Meshlab software under the original data set and H-RBFs method reconstruction result on level 6 are shown in Fig.~\ref{t14}, where the original data set is also the same as the point on level 6. It can be seen from Fig.~\ref{t14} that the outline of the human hand is clearly visible on level 6, and the streaks on the palm can be can be clearly reconstructed. By utilizing the surface reconstruction results of Meshlab software as a reference and comparing with the reconstruction result on level 6, we can find that the H-RBFs method can clearly reconstruct the local features, and there is no visual difference in the H-RBFs reconstruction result compared to the reference result.
\subsection{Oil pump}
\par Implicit surface reconstruction technology is widely used in the field of machinery, including product design, mold manufacturing, structural analysis and so on. In this section, we use the H-RBFs method for surface reconstruction of oil pump, which plays an important role in optimizing the combustion process and improving fuel efficiency and power performance. The point cloud data can be obtained in \cite{33}. The initial shape parameter is $\varepsilon_{0}=0.7$ and the extended distance is chosen to be $\frac{d_{min}}{300}$. We also construct a nested set of six levels, where the level 1 point set has 484 points and the level 6 point set has 15467 surface points.
\begin{figure}[H]
\centering
\subfigure{
\begin{minipage}{0.25\linewidth}
\hspace{-1.1cm}
\includegraphics[width=2.0in]{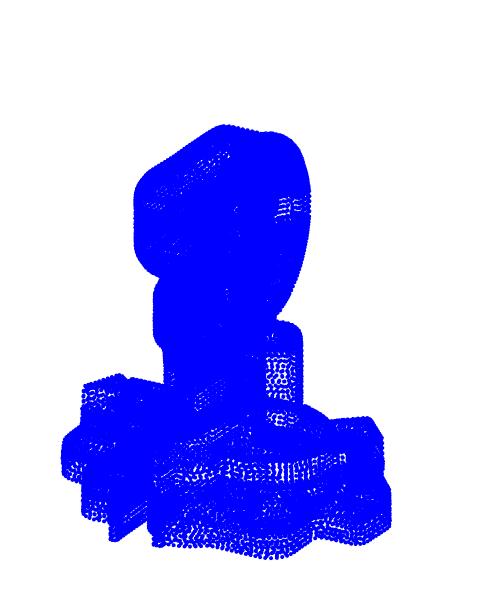}
\caption*{\hspace{-1.1cm}(a) scanning points}
\end{minipage}%
}%
\subfigure{
\begin{minipage}{0.25\linewidth}
\hspace{-1.1cm}
\includegraphics[width=2.0in]{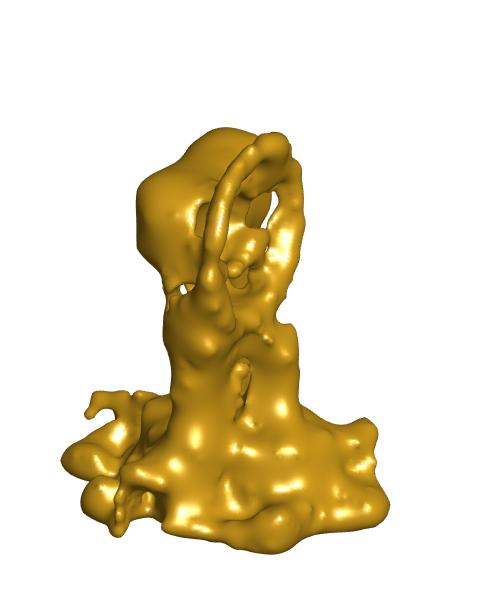}
\caption*{\hspace{-1.1cm}(b) level 1}
\end{minipage}%
}%
\subfigure{
\begin{minipage}{0.25\linewidth}
\hspace{-1.1cm}
\includegraphics[width=2.0in]{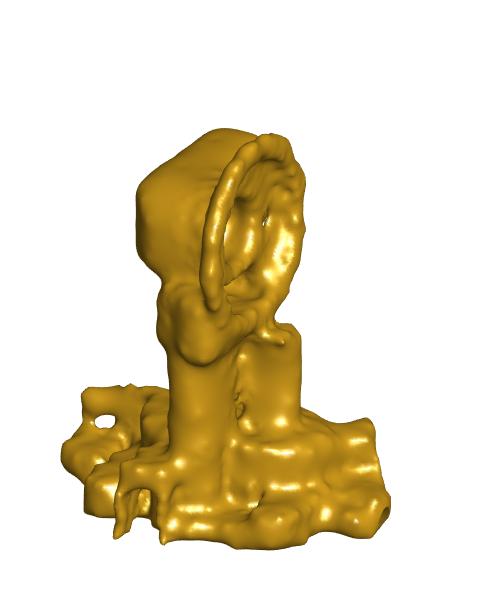}
\caption*{\hspace{-1.1cm}(c) level 3}
\end{minipage}
}%
\subfigure{
\begin{minipage}{0.25\linewidth}
\hspace{-1.1cm}
\includegraphics[width=2.0in]{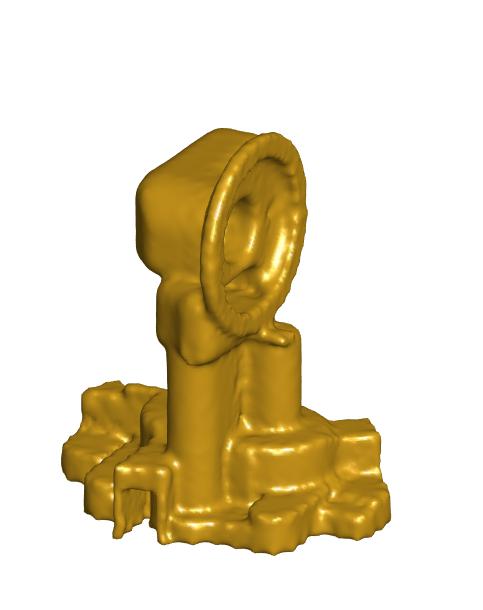}
\caption*{\hspace{-1.1cm}(d) level 5}
\end{minipage}
}%
\caption{The plots of oil pump scanning points and H-RBFs reconstruction results at different levels.}\label{t15}
\end{figure}
\par
\begin{figure}[H]
  \centering
  \begin{minipage}{0.5\textwidth}
    \centering
\raisebox{0\height}{
    \includegraphics[width=\textwidth]{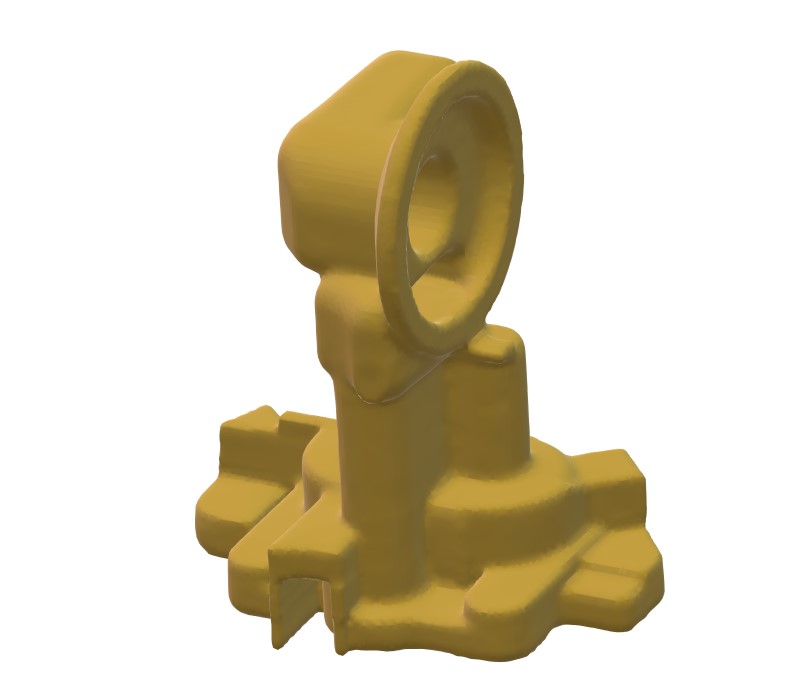}}
  \end{minipage}\hfill
  \begin{minipage}{0.5\textwidth}
    \centering
    \includegraphics[width=\textwidth]{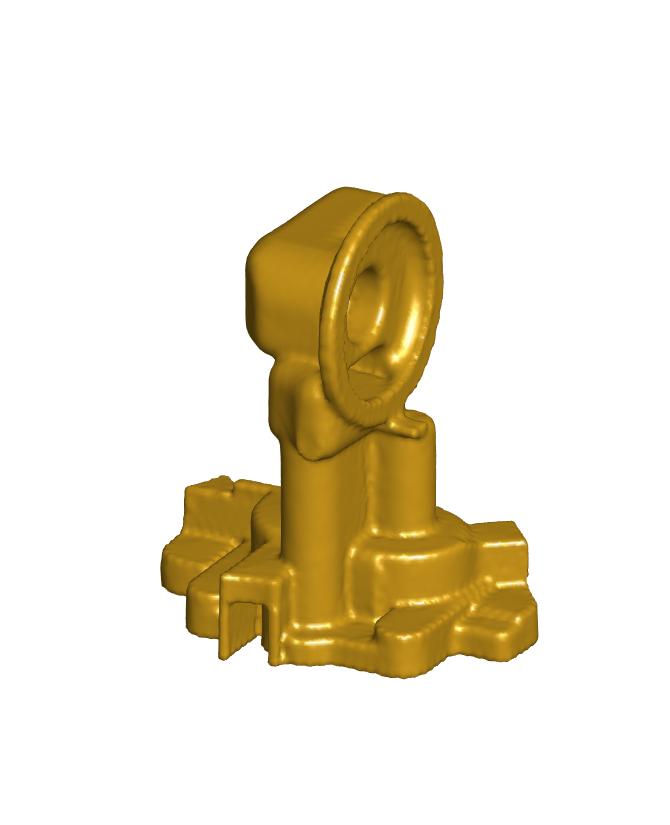}
  \end{minipage}
  \caption{Meshlab software surface reconstruction result (left) and H-RBFs method reconstruction result on level 6 (right).}
  \label{t16}
\end{figure}

 As shown in Fig.~\ref{t15}, the reconstruction results of the H-RBFs method for oil pump on levels 1, 3, and 5 are exhibited, respectively. It can be seen from Fig.~\ref{t15} that the basic shape of the oil pump can only be vaguely seen on level 1. Meanwhile, it can reflect the basic shape of the oil pump on level 3, but it cannot clearly depict the local features and the surface is not smooth. When reconstruction by utilizing the H-RBFs method on level 5, the information of oil pump can be characterized. The surface reconstruction result by utilizing Meshlab software under the original data set and H-RBFs method on level 6 are shown in Fig.~\ref{t16}, where the original data set has 30933 surface points. By utilizing the surface reconstruction result of Meshlab software as a reference and comparing with the reconstruction result on level 6, we can find that the H-RBFs method can clearly reconstruct the local features without visual differences.
\section{Conclusions}
\par A fast hierarchical radial basis functions method combining a novel truncated exponential radial basis function with strict positive definite properties to reconstruct 3D implicit surface is studied in this paper. By constructing a set of nested multilevel point sets and scaling the compactly supported radial basis functions with variable support radii, we build the hierarchical radial basis functions (H-RBFs) trial space in $\mathbb{R}^{3}$. Meanwhile, the least squares technique is used to find the optimal solution in the H-RBFs trial space.
\par A large number of implicit surfaces including classical models, oil pump, human skeletons and body parts are reconstructed by using the H-RBFs method. From the reconstruction results, we can find that with the encryption of the point set, the reconstruction results are more accurate and the local features can be accurately described. Meanwhile, by comparing with the reference reconstruction results, the presented method can obtain satisfactory reconstruction results in a relatively small number of point sets, which effectively reduces the computational cost. The H-RBFs method is fast, easy to implement and can be extended to other problems. Meanwhile, we will consider noise as well as reconstruction in case of missing data, which will be our future work.

\end{document}